\documentclass[11pt,twoside]{amsart}
\usepackage[T1]{fontenc}
\usepackage[utf8]{inputenc}
\usepackage{amssymb}
\usepackage{xcolor}
\usepackage[noadjust]{cite}
\usepackage{indentfirst}
\usepackage{microtype}
\DeclareMicrotypeSet[expansion]{textT}{encoding=T1,family={cmr,cmss}}
\UseMicrotypeSet[expansion]{textT}
\usepackage{enumitem}
\allowdisplaybreaks[4]
\usepackage[colorlinks=true,hypertexnames=false,hyperfootnotes=false,
linkcolor=blue,anchorcolor=red,citecolor=blue,urlcolor=black,
linktocpage,pdfpagelabels,bookmarksnumbered,bookmarksopen]{hyperref}
\usepackage[hyperpageref]{backref}
\hypersetup{pdfauthor={Baihong Li, Jarosław Mederski and Xiangjian Zeng},
	pdftitle={A sharp Born--Infeld logarithmic Sobolev inequality and ground states},
	pdfsubject={Ground states, sharp constants and asymptotic behavior},
	pdfkeywords={Born--Infeld operator, logarithmic Sobolev inequality, ground states, sharp constant}}
\renewcommand*{\backrefalt}[4]{\ifnum#1>0\relax#2\fi}

\setlist[enumerate]{leftmargin=*,itemsep=3pt}
\setlist[enumerate,1]{label=\textup{(\roman*)}}
\setlist[enumerate,2]{label=\textup{(\alph*)}}

\numberwithin{equation}{section}

\newtheorem{theorem}{Theorem}[section]
\newtheorem{proposition}[theorem]{Proposition}
\newtheorem{lemma}[theorem]{Lemma}
\theoremstyle{definition}
\newtheorem{definition}[theorem]{Definition}
\newtheorem{remark}[theorem]{Remark}

\newcommand{\CN}{\mathcal C_N}
\newcommand{\R}{\mathbb R}
\newcommand{\D}{\mathcal D}
\newcommand{\K}{\mathcal K}
\newcommand{\I}{\mathcal I_\omega}
\newcommand{\Poh}{\mathcal P_\omega}
\newcommand{\M}{\mathcal M_\omega}
\newcommand{\dx}{\,dx}
\newcommand{\norm}[1]{\lVert#1\rVert}
\DeclareMathOperator{\diver}{div}

\title[Born--Infeld logarithmic Sobolev inequality and ground states]
{A sharp Born--Infeld logarithmic Sobolev inequality and ground states}

\author[B. Li]{Baihong Li}
\address[B.~Li]{School of Mathematics, Jilin University,
	Changchun 130012, P.R. China}
\email{\href{mailto:bhlimath@zohomail.com}{bhlimath@zohomail.com}}

\author[J. Mederski]{Jaros\l aw Mederski}
\address[J.~Mederski]{Institute of Mathematics, Polish Academy of Sciences,
	ul.~\'Sniadeckich 8, 00-656 Warsaw, Poland, and Faculty of Mathematics
	and Computer Science, Nicolaus Copernicus University,
	ul.~Chopina 12/18, 87-100 Toru\'n, Poland}
\email{\href{mailto:jmederski@impan.pl}{jmederski@impan.pl}}

\author[X. Zeng]{Xiangjian Zeng}
\address[X.~Zeng]{Institute of Mathematics, Polish Academy of Sciences,
	ul.~\'Sniadeckich 8, 00-656 Warsaw, Poland, and Faculty of Mathematics,
	Informatics and Mechanics, University of Warsaw,
	ul.~Banacha 2, 02-097 Warsaw, Poland}
\email{\href{mailto:xzeng@impan.pl}{xzeng@impan.pl}}

\date{}

\begin{document}
	\begin{abstract}
		We study the Born--Infeld equation
		\[
		-\diver\!\left(\frac{\nabla u}{\sqrt{1-|\nabla u|^2}}\right)+\omega u
		=u\log u^2\qquad\text{in }\R^N,
		\]
		where $N\ge3$ and $\omega\in\R$. For every $\omega$ we find a ground
		state by minimizing the energy on a Pohozaev-type constraint, and we
		show that every minimizing sequence is relatively compact up to
		translations. Ground states are of class $\mathcal C^2$ and, up to a translation
		and a change of sign, positive, radially symmetric and radially
		decreasing. Then we prove the sharp logarithmic Sobolev inequality
		\[
		\int_{\R^N}u^2\log u^2\dx
		\le \frac2N\log\!\left(\CN\int_{\R^N}
		\bigl(1-\sqrt{1-|\nabla u|^2}\bigr)\dx\right)
		\]
		for all $u\in H^1(\R^N)$ such that $\norm u_2=1$ and $|\nabla u|\le1$
		almost everywhere. We express the optimal constant $\CN$ in terms of
		the ground-state energy and characterize all extremals as rescaled
		ground states. We also show that, after centering and rescaling,
		positive ground states converge to a Gaussian as $\omega\to-\infty$
		and to a cone as $\omega\to+\infty$.
	\end{abstract}
	
	\maketitle
	
	\section{Introduction and main results}\label{sec:intro}
	We study ground states of the Born--Infeld equation
	\begin{equation}\label{eq:main}
		-\diver\!\left(\frac{\nabla u}{\sqrt{1-|\nabla u|^2}}\right)+\omega u
		=u\log u^2\qquad\text{in }\R^N,
	\end{equation}
	where $N\ge3$ and $\omega\in\R$.
	For functions with unit $L^2$ norm and $|\nabla u|\le1$ almost
	everywhere, we look for the optimal constant in a logarithmic upper bound
	for the entropy $\int_{\R^N}u^2\log u^2\dx$ in terms of the Born--Infeld
	kinetic energy. Theorem~\ref{thm:sharp} gives this constant and
	characterizes all extremals as dilations of ground states of
	\eqref{eq:main}.
	
	The differential operator in \eqref{eq:main} appears in the
	electromagnetic theory introduced by Born and Infeld \cite{BI} as a
	nonlinear alternative to the Maxwell theory. The new theory was
	designed to solve the infinite energy problem of the point charge.
	In the Maxwell theory the electrostatic potential of a point charge
	has infinite energy. In the Born--Infeld theory the Maxwell Lagrangian is
	replaced by a nonlinear one, in the same way in which special
	relativity bounds the velocity of a particle by the speed of light,
	and in suitable units the electrostatic potential $u$ generated by a
	charge density $\rho$ solves
	\begin{equation}\label{eq:BIrho}
		-\diver\!\left(\frac{\nabla u}{\sqrt{1-|\nabla u|^2}}\right)=\rho
		\qquad\text{in }\R^N .
	\end{equation}
	For a point charge in $\R^3$, the solution satisfies $|\nabla u|<1$
	away from the charge, and the electrostatic field has finite energy.
	The same operator describes spacelike hypersurfaces of
	prescribed mean curvature in the Lorentz--Minkowski space, see
	Bartnik and Simon \cite{BS}, and the Born--Infeld Lagrangian
	reappears in string theory as the low-energy effective action of
	D-branes \cite{Gi}. For the mathematical theory of \eqref{eq:BIrho}
	with a measure or an integrable function $\rho$ we refer to Kiessling
	\cite{Ki}, Bonheure, d'Avenia and Pomponio \cite{BdAP} and the
	references therein. The presence of a magnetic field, for Lagrangians
	interpolating between the Maxwell and the Born--Infeld ones, was
	studied by d'Avenia and the second author \cite{dAM}.
	
	When the charge density depends on the potential itself, that is,
	$\rho=g(u)$ in \eqref{eq:BIrho}, one obtains the nonlinear
	Born--Infeld equation
	\begin{equation}\label{eq:BIg}
		-\diver\!\left(\frac{\nabla u}{\sqrt{1-|\nabla u|^2}}\right)=g(u)
		\qquad\text{in }\R^N .
	\end{equation}
	Radial solutions were obtained for power
	nonlinearities \cite{BDD}. In the negative mass case,
	where $g'(0)>0$, oscillatory radial solutions that decay to zero
	at infinity were constructed in \cite{Po}.
	A natural framework for \eqref{eq:BIg} is the
	nonsmooth critical point theory of Szulkin \cite{Sz}. Combined with a
	monotonicity trick, it yields infinitely many radial solutions
	\cite{BIMM}, and the same paper contains a regularity theorem for weak
	solutions. Under assumptions of Berestycki--Lions type on $g$,
	a finite-energy radial solution was obtained in \cite{MP}.
	By minimizing the energy on a Pohozaev-type constraint, the authors
	of \cite{BIM} proved the first general existence theorem for ground
	states of \eqref{eq:BIg}. Under the additional assumption that $g$
	is odd, they also constructed nonradial solutions for $N\ge4$.
	This approach was extended to a nonlocal
	nonlinearity of Choquard type in \cite{MZ}.
	The existence results cited above for local nonlinearities
	do not cover the regime $g(s)/s\to-\infty$ as $s\to0$.
	
	This is the case for \eqref{eq:main}, where
	$g(s)=s\log s^2-\omega s$. Following \cite{Med}, we call it the
	\emph{infinite mass} case.
	Here and below $s\log s^2$ and $s^2\log s^2$ are understood as $0$ at
	$s=0$. The logarithmic nonlinearity is the model case, and it is
	distinguished on physical grounds. It was introduced by
	Bia{\l}ynicki-Birula and Mycielski \cite{BM} as the only nonlinearity
	for which the wave function of noninteracting subsystems remains a
	product of the wave functions of the subsystems, and it has since
	been used in quantum optics, nuclear physics, Bose--Einstein
	condensation and effective theories of quantum gravity, see
	\cite{dAMS,Zl} and the references therein. For the Laplacian, that
	is, for the logarithmic Schr\"odinger equation
	\[
	-\Delta u+\omega u=u\log u^2\qquad\text{in }\R^N,
	\]
	the ground states are the explicit Gaussians found in \cite{BM},
	called Gaussons, see \cite{dAMS}.
	
	The energy functional of the logarithmic Schr\"odinger equation
	is not of class $\mathcal C^1$ on $H^1(\R^N)$, because $u^2\log u^2$ need
	not be integrable. For this reason, the equation has been studied by
	nonsmooth variational methods in \cite{dAMS,JS,SS,SSerr} and, with a
	partially confining potential, in \cite{LMZ}
	
	In our problem \eqref{eq:main}, the Born--Infeld kinetic term
	introduces a second source of nonsmoothness. Since
	$\frac{d}{ds}\bigl(\frac12s^2\log s^2\bigr)=s\log s^2+s$, solutions of
	\eqref{eq:main} are formally critical points of the energy functional
	\begin{equation}\label{eq:energy}
		\I(u):={}\int_{\R^N}\Bigl(1-\sqrt{1-|\nabla u|^2}\Bigr)\dx
		+\frac{\omega+1}{2}\int_{\R^N}u^2\dx-\frac12\int_{\R^N}u^2\log u^2\dx .
	\end{equation}
	The kinetic density $1-\sqrt{1-|\nabla u|^2}$ is finite only for
	$|\nabla u|\le1$. Since the norm of $H^1(\R^N)$ does not control
	$\norm{\nabla u}_\infty$, arbitrarily small perturbations in
	$H^1(\R^N)$ of a function satisfying this constraint violate it, so
	the kinetic part is not differentiable at any point in the usual
	sense. Moreover, the kinetic density has an infinite derivative at
	$|\nabla u|=1$. The integral
	$\int_{\R^N}u^2\log u^2\dx$ may equal $-\infty$ on $H^1(\R^N)$, so the
	potential part is not of class $\mathcal C^1$ either.
	Thus the energy is finite only for functions $u$ with
	$|\nabla u|\le1$ and $u^2\log u^2\in L^1(\R^N)$. The set of such
	functions is not open in $H^1(\R^N)$, which complicates the passage from
	a constrained minimizer to a solution of the equation.
	
	For the logarithmic Schr\"odinger equation, the substitution
	$u=e^{\omega/2}v$ eliminates the parameter~$\omega$.
	For the Born--Infeld equation, however, this substitution
	transforms the gradient constraint into $|\nabla v|\le e^{-\omega/2}$,
	so that the dependence on $\omega$ persists.
	The dilation $u\mapsto tu(\cdot/t)$ preserves the
	gradient constraint. It allows us first to prove a sharp inequality at a
	fixed frequency~$\omega$ and then, by optimizing over $\omega$, to obtain
	the inequality of Theorem~\ref{thm:sharp}.
	
	Our approach combines the methods developed for the two
	equations separately. We use the nonsmooth critical point theory of
	Szulkin \cite{Sz} and the regularity theorem for the Born--Infeld
	operator from \cite{BIMM}. As in \cite{BIM,MZ}, we minimize the energy
	on the Pohozaev-type constraint associated with the dilations
	$u\mapsto tu(\cdot/t)$, and as in \cite{JS,LMZ,SS}, we split the
	logarithmic term into a convex singular part and a part of class
	$\mathcal C^1$ on $H^1(\R^N)$.
	
	Two points of the proof deserve a comment. First, to show that
	a constrained minimizer is a critical point of the energy in the sense
	of Szulkin, we prove an abstract result, Theorem~\ref{thm:abstract},
	which requires neither the differentiability of the convex part of the
	energy nor a manifold structure of the constraint, and which may be of
	independent interest. Second, the compactness is obtained in an
	elementary way. Since functions satisfying the gradient constraint are
	$1$-Lipschitz and $F_2$ vanishes near zero, a covering argument
	shows that, for every bounded sequence $(u_n)\subset\K$ in
	$H^1(\R^N)$, only finitely many profiles contribute to the
	limit of $\int_{\R^N}F_2(u_n)\dx$ along a suitable subsequence.
	See Proposition~\ref{prop:profile} for details.
	
	Throughout, $X:=H^1(\R^N)$ with the norm
	$\norm u_X:=\bigl(\norm{\nabla u}_2^2+\norm u_2^2\bigr)^{1/2}$. We consider the sets
	\[
	\K:=\{u\in X:|\nabla u|\leq1\text{ a.e. on }\R^N\},\qquad
	\D:=\Bigl\{u\in\K:\int_{\R^N}|u^2\log u^2|\dx<\infty\Bigr\}.
	\]
	For $u\in\K$ we write
	\[
	K(u):=\int_{\R^N}\Bigl(1-\sqrt{1-|\nabla u|^2}\Bigr)\dx,
	\qquad M(u):=\int_{\R^N}u^2\dx,
	\qquad L(u):=\int_{\R^N}u^2\log u^2\dx ,
	\]
	where $L(u)\in[-\infty,\infty)$, because the positive part of
	$u^2\log u^2$ is integrable by Lemma~\ref{lem:bounded}. Moreover,
	$L(u)=-\infty$ if and only if $u\in\K\setminus\D$. For $u\in\D$, the
	energy \eqref{eq:energy} reads
	\[
	\I(u)=K(u)+\frac{\omega+1}{2}M(u)-\frac12L(u).
	\]
	
	The constraint on which we minimize comes from the Pohozaev
	identity. Multiplying \eqref{eq:main} by $u$ and by $x\cdot\nabla u$
	and integrating by parts, one obtains formally
	\[
	T(u)=L(u)-\omega M(u)\qquad\text{and}\qquad T(u)=N\,\I(u),
	\qquad\text{where}\quad
	T(u):=\int_{\R^N}\frac{|\nabla u|^2}{\sqrt{1-|\nabla u|^2}}\dx .
	\]
	Eliminating $T(u)$ yields $\Poh(u)=0$, where
	\begin{equation}\label{eq:P}
		\Poh(u):=NK(u)+\frac{(N+2)\omega+N}{2}M(u)-\frac{N+2}{2}L(u),
		\qquad u\in\D.
	\end{equation}
	For finite-energy weak solutions both identities are justified in
	Lemma~\ref{lem:identities}, after the regularity of weak solutions
	has been established in Section~\ref{sec:regularity}.
	
	The functional $\Poh$ has a variational meaning. For $t>0$ let
	$S_tu(x):=tu(x/t)$. Since $\nabla S_tu(x)=\nabla u(x/t)$, the scaling
	$S_t$ preserves the constraint $|\nabla u|\le1$. By
	\eqref{eq:scaling}, the function $t\mapsto\I(S_tu)$ is
	differentiable on $(0,\infty)$ and
	\[
	\Poh(u)=\frac{d}{dt}\I(S_tu)\Big|_{t=1},
	\]
	that is, $\Poh(u)=0$ exactly when $\I$ is stationary at $u$ along the
	fiber $t\mapsto S_tu$. For the logarithmic Schr\"odinger equation one
	works instead on the Nehari set, defined by the same condition along
	the fibers $t\mapsto tu$, see for instance \cite{LMZ}. These fibers are
	not suitable here, because they do not preserve the constraint
	$|\nabla u|\le1$. Therefore, we
	minimize $\I$ on the set
	\[
	\M:=\{u\in\D\setminus\{0\}:\Poh(u)=0\}
	\]
	and define
	\[
	c_\omega:=\inf_{u\in\M}\I(u).
	\]
	A minimizing sequence is a sequence $(u_n)\subset\M$ with
	$\I(u_n)\to c_\omega$ as $n\to\infty$, and a minimizer on $\M$ is $u\in\M$ with
	$\I(u)=c_\omega$. Every nonzero finite-energy weak solution of
	\eqref{eq:main} belongs to $\M$, see Lemma~\ref{lem:identities}.
	Moreover, for every $u\in\D\setminus\{0\}$ the function
	$t\mapsto\I(S_tu)$ has a unique maximum point on $(0,\infty)$, and
	$S_tu\in\M$ exactly at this point, see Lemma~\ref{lem:fiber}. In
	particular,
	\begin{equation}\label{eq:ground-level}
		c_\omega=\inf_{u\in\D\setminus\{0\}}\max_{t>0}\I(S_tu).
	\end{equation}
	\begin{definition}\label{def:solution}
		A \emph{finite-energy weak solution} of \eqref{eq:main} is a function $u\in\D$ such that
		$(1-|\nabla u|^2)^{-1/2}\in L^1_{\rm loc}(\R^N)$ and
		\begin{equation}\label{eq:weak}
			\int_{\R^N}\frac{\nabla u\cdot\nabla\eta}{\sqrt{1-|\nabla u|^2}}\dx
			=\int_{\R^N}\bigl(u\log u^2-\omega u\bigr)\eta\dx
			\qquad\text{for all }\eta\in\mathrm{Lip}_c(\R^N),
		\end{equation}
		where $\mathrm{Lip}_c(\R^N)$ denotes the space of Lipschitz functions
		on $\R^N$ with compact support.
		A \emph{ground state} is a nonzero finite-energy weak solution of least energy
		among all nonzero finite-energy weak solutions.
	\end{definition}
	By Lemma~\ref{lem:bounded}, every $u\in\D$ is bounded and
	$1$-Lipschitz, so $\rho:=u\log u^2-\omega u$ is bounded and the
	right-hand side of \eqref{eq:weak} is well defined. The left-hand side
	is well defined if $(1-|\nabla u|^2)^{-1/2}\in L^1_{\rm loc}(\R^N)$.
	This integrability condition does not follow from membership in $\D$
	alone. For example, $u(x)=(1-|x|)_+$ belongs to $\D$, but
	$|\nabla u|=1$ almost everywhere in the unit ball. For $u\in\D$,
	Definition~\ref{def:solution} is equivalent to
	\cite[Definition~2.1]{BIMM} for \eqref{eq:BIrho} with this $\rho$.
	
	Our first main result reads as follows.
	
	\begin{theorem}\label{thm:main}
		Let $N\geq3$ and $\omega\in\R$. Then $0<c_\omega<\infty$, and the
		following statements hold.
		\begin{enumerate}
			\item For every minimizing sequence $(u_n)\subset\M$ there are
			$y_n\in\R^N$ and a minimizer $u$ on $\M$ such that, up to a
			subsequence, $u_n(\cdot+y_n)\to u$ in $X$ as $n\to\infty$.
			\item The minimizers on $\M$ are precisely the ground states of
			\eqref{eq:main}.
			\item Every finite-energy weak solution $u$ of \eqref{eq:main}
			satisfies $u\in \mathcal C^2(\R^N)$ and $\norm{\nabla u}_\infty<1$.
			\item Every ground state has the form $u=\pm W(|\cdot-x_0|)$ for some
			$x_0\in\R^N$ and some $W\in \mathcal C^2([0,\infty))$ with $W>0$ on
			$[0,\infty)$ and $W'<0$ on $(0,\infty)$.
		\end{enumerate}
	\end{theorem}
	\begin{remark}
		The profile $W$ in Theorem~\ref{thm:main}\textup{(iv)} may depend on the
		ground state. Uniqueness of ground states, explicit formulas and
		prescribed-mass problems are not addressed here.
	\end{remark}
	
	For comparison, we recall the Euclidean form of the logarithmic Sobolev
	inequality of Gross \cite{Gr}: every $u\in H^1(\R^N)$ with
	$\norm u_2=1$ satisfies
	\[
	\int_{\R^N}u^2\log u^2\dx
	\le \frac N2\log\!\left(\frac{2}{\pi eN}
	\int_{\R^N}|\nabla u|^2\dx\right).
	\]
	For smooth compactly supported functions this follows from
	\cite[Theorem~2, (4)]{We} with $q=2$, and a variational proof in
	$H^1(\R^N)$ is given in \cite{Med}. By a result of Carlen \cite{Ca},
	equality holds precisely for the $L^2$-normalized Gaussians, up to a
	change of sign. Our next result is the counterpart of this inequality
	for the Born--Infeld kinetic energy.
	
	\begin{theorem}[Sharp Born--Infeld logarithmic Sobolev inequality]\label{thm:sharp}
		For every $u\in\K$ with $\norm u_2=1$,
		\begin{equation}\label{eq:sharp}
			\int_{\R^N}u^2\log u^2\dx
			\le \frac2N\log\!\left(\CN\int_{\R^N}
			\bigl(1-\sqrt{1-|\nabla u|^2}\bigr)\dx\right),
		\end{equation}
		where
		\[
		\CN:=\max_{\omega\in\R}\frac{e^{N(\omega+1)/2}}{c_\omega}.
		\]
		The maximum is attained and the constant $\CN$ is optimal. More
		precisely, equality holds in \eqref{eq:sharp} if and only if
		$u=S_{t_*}w$, where $w$ is a ground state of \eqref{eq:main} at a
		frequency $\omega_*$ at which the maximum is attained, and
		\[
		t_*:=(Nc_{\omega_*})^{-1/(N+2)}.
		\]
		Moreover, every ground state $w$ at such a frequency $\omega_*$
		satisfies $K(w)=c_{\omega_*}$ and $M(w)=Nc_{\omega_*}$.
	\end{theorem}
	
	\begin{remark}
		The constraint $\norm u_2=1$ in Theorem~\ref{thm:sharp} can be removed
		by means of the dilations $S_t$. For $u\in\D\setminus\{0\}$ let
		$s(u):=L(u)/M(u)$. By \eqref{eq:scaling},
		\[
		M(S_tu)=t^{N+2}M(u),\qquad K(S_tu)=t^NK(u),\qquad
		s(S_tu)=s(u)+2\log t\qquad\text{for }t>0,
		\]
		so that the quotient $e^{Ns(u)/2}/K(u)$ is invariant under the
		dilations, and $\norm{S_tu}_2=1$ for $t=M(u)^{-1/(N+2)}$. Since
		$L(u)=-\infty$ for $u\in\K\setminus\D$, the inequality \eqref{eq:sharp}
		is therefore equivalent to
		\begin{equation}\label{eq:sharp-mass}
			\frac{L(u)}{M(u)}\le\frac2N\log\!\bigl(\CN K(u)\bigr)
			\qquad\text{for every }u\in\K\setminus\{0\},
		\end{equation}
		with the same optimal constant. Equality holds in \eqref{eq:sharp-mass}
		if and only if $u=S_tw$ for some $t>0$ and some $w$ as in
		Theorem~\ref{thm:sharp}.
		In particular, choosing $t=(k/K(w))^{1/N}$, we obtain
		\[
		\max\bigl\{s(u):u\in\D,\ K(u)=k\bigr\}=\frac2N\log(\CN k)
		\qquad\text{for every } k>0.
		\]
	\end{remark}
	
	The proof of Theorem~\ref{thm:sharp} consists of two steps. First, for
	every fixed $\omega$ we prove a sharp inequality whose nonzero extremals
	are exactly the ground states at the frequency~$\omega$, see
	Proposition~\ref{prop:fixed-frequency}. Then we optimize over $\omega$
	and apply a suitable dilation $S_t$, which gives \eqref{eq:sharp}. In
	order to show that the maximum over $\omega$ is attained, we study
	$c_\omega$ and the ground states as $\omega\to\pm\infty$. The two limits
	require different rescalings. Let
	\begin{equation}\label{eq:Vpm}
		V_{-\infty}(x):=e^{(N-|x|^2)/2},\qquad
		V_{+\infty}(x):=(A_N-|x|)_+,\qquad
		A_N:=\exp\Bigl(\sum_{k=2}^{N+1}\frac1k\Bigr),
	\end{equation}
	where $s_+:=\max\{s,0\}$, and let $|B_1|$ be the Lebesgue measure of
	the unit ball of $\R^N$.
	By Theorem~\ref{thm:main}\textup{(iv)}, after a change of sign and a
	translation, every ground state is positive and radially symmetric about
	the origin.
	
	\begin{theorem}[Asymptotic behavior as $\omega\to\pm\infty$]\label{thm:omega-limits}
		For $\omega\in\R$, let $u_\omega$ be a positive ground state of
		\eqref{eq:main} which is radially symmetric about the origin. Then the following hold:
		\begin{enumerate}
			\item As $\omega\to-\infty$,
			\[
			e^{-\omega/2}u_\omega\to V_{-\infty}\qquad\text{in }H^1(\R^N)
			\]
			and
			\[
			c_\omega=\frac12e^N\pi^{N/2}\,e^{\omega}
			+\frac{N(N+2)}{2^{N/2+7}}e^{2N}\pi^{N/2}\,e^{2\omega}+o(e^{2\omega}).
			\]
			\item As $\omega\to+\infty$,
			\[
			e^{-\omega/2}u_\omega(e^{\omega/2}\,\cdot\,)\to V_{+\infty}
			\qquad\text{in }H^1(\R^N)\cap L^\infty(\R^N),
			\]
			and
			\[
			c_\omega=\frac{2|B_1|A_N^{N+2}}{(N+1)(N+2)^2}\,e^{(N+2)\omega/2}
			+|B_1|A_N^N\,e^{N\omega/2}+o(e^{N\omega/2}).
			\]
		\end{enumerate}
	\end{theorem}
	
	In particular, since $N>2$, the quotient $e^{N(\omega+1)/2}/c_\omega$
	tends to zero as $\omega\to\pm\infty$. Since $c_\omega$ depends
	continuously on $\omega$, see Section~\ref{sec:omega-limits}, the
	maximum in Theorem~\ref{thm:sharp} is attained.
	
	Theorem~\ref{thm:omega-limits} shows how the Born--Infeld
	inequality in Theorem~\ref{thm:sharp} connects the classical Euclidean
	logarithmic Sobolev inequality with the sharp logarithmic inequality
	for Lipschitz functions \cite[Theorem~1.1 and Corollary~3.1]{LMZLip}.
	The limiting Gaussian $V_{-\infty}$, a ground state of
	$-\Delta v=v\log v^2$ \cite{BM}, attains equality in \eqref{eq:LSI},
	while the limiting cone $V_{+\infty}$ attains equality in
	\eqref{eq:lip-log-LMZ}. Under the same rescalings, the fixed-frequency
	inequality in Proposition~\ref{prop:fixed-frequency} yields the limiting
	inequalities of Lemma~\ref{lem:limit-inequalities}.
	See Remark~\ref{rem:limits}\textup{(ii)} for the extension to
	$H^1(\R^N)$ as $\omega\to-\infty$.
	
	The formula for $\CN$ involves the ground-state energy
	$c_\omega$. We now give explicit bounds depending only on $N$. Let
	\begin{equation}\label{eq:cone-data}
		h_N:=\sum_{j=3}^{N+2}\frac1j,\qquad
		H_N:=\left(\frac{(N+1)(N+2)}{2|B_1|}\right)^{1/(N+2)},\qquad
		\Lambda_N:=\frac{e^{-Nh_N}}{|B_1|}.
	\end{equation}
	Here $H_N$ is the height of the cone $Z(x):=(H_N-|x|)_+$ with
	$\norm Z_2=1$, and $\Lambda_N$ is the value of the quotient
	$e^{Ns(u)/2}/K(u)$ at $u=Z$. In particular, $\CN\ge\Lambda_N$ by
	\eqref{eq:sharp-mass}.
	
	\begin{theorem}\label{thm:bounds}
		For every $N\ge3$, the optimal constant $\CN$ satisfies
		\begin{equation}\label{eq:CN-bounds}
			\frac{N}{N-1}\left(1-\frac1{(N-1)^2}\right)^{(N-2)/2}\Lambda_N
			<\CN<
			\frac4{\pi eN}\bigl(H_N e^{-h_N}\bigr)^{N-4/N}.
		\end{equation}
	\end{theorem}
	
	The lower bound is obtained by testing \eqref{eq:sharp-mass} with the
	cones $bZ$ and optimizing over the slope $b\in(0,1]$.
	It is strict, because every extremal is nonzero everywhere by
	Theorems~\ref{thm:main} and~\ref{thm:sharp}, so that no cone is an
	extremal. For the upper bound we apply both the Euclidean logarithmic
	Sobolev inequality and the sharp logarithmic inequality for Lipschitz
	functions to an extremal of \eqref{eq:sharp}.
	
	The paper is organized as follows. In Section~\ref{sec:framework} we
	introduce the variational framework and prove the Pohozaev identity. In
	Section~\ref{sec:compactness} we show that minimizing sequences are
	relatively compact up to translations, and in
	Section~\ref{sec:criticality} that minimizers are weak solutions. In
	Section~\ref{sec:symmetry} we complete the proof of
	Theorem~\ref{thm:main} and prove the sharp inequality at a fixed
	frequency. Finally, in Section~\ref{sec:omega-limits} we prove
	Theorems~\ref{thm:omega-limits}, \ref{thm:sharp} and~\ref{thm:bounds}.
	
	\section{Preliminaries and variational framework}\label{sec:framework}
	
	\subsection{The working space and the admissible classes}\label{sec:space}
	In
	\cite{BIM,MZ} the space $X$ is replaced by
	\[
	X_1:=\{u\in H^1(\R^N):\nabla u\in L^{2j_0}(\R^N,\R^N)\},\qquad
	\norm{u}_{X_1}:=\norm{u}_{X}+\norm{\nabla u}_{2j_0},\qquad 2j_0>N,
	\]
	whose norm gives an embedding into $L^\infty(\R^N)$. In our setting
	this is not needed. The smooth part $\int_{\R^N}F_2(u)\dx$ of the
	logarithmic term, defined in Section~\ref{sec:splitting}, is of class
	$\mathcal C^1$ on $X$, and every $u\in\K$ is bounded by
	Lemma~\ref{lem:bounded}. We extend $\I$ by $+\infty$ to
	$X\setminus\D$.
	
	Throughout, $\phi:\R^N\to[0,+\infty]$ denotes the integrand of $K$,
	\[
	\phi(p):=1-\sqrt{1-|p|^2}\quad(|p|\le1),\qquad
	\phi(p):=+\infty\quad(|p|>1),
	\]
	so that $K(u)=\int_{\R^N}\phi(\nabla u)\dx$ for $u\in\K$, while the
	right-hand side equals $+\infty$ for $u\in X\setminus\K$. The
	elementary estimate
	\begin{equation}\label{eq:kineticbounds}
		\tfrac12|p|^2\leq\phi(p)\leq|p|^2\qquad(|p|\leq1)
	\end{equation}
	shows that $K(u)$ is comparable to $\norm{\nabla u}_2^2$ on $\K$. Extended by
	$+\infty$ outside $\K$, $K$ is convex and weakly lower semicontinuous on
	$X$, because $\phi$ is convex and lower semicontinuous.
	The set $\K$ is convex and closed in $X$. Hence it is weakly closed
	in $X$ by Mazur's theorem.
	
	As in \cite[proof of Theorem~1.2]{BIM}, the expansion
	$1-\sqrt{1-z}=\sum_{j\ge1}b_jz^j$ with $b_j>0$, valid on $[0,1]$, and
	the monotone convergence theorem give
	\begin{equation}\label{eq:Kseries}
		K(w)=\sum_{j\ge1}b_j\int_{\R^N}|\nabla w|^{2j}\dx\qquad(w\in\K).
	\end{equation}
	
	\begin{lemma}\label{lem:bounded}
		Every $u\in\K$ has a globally $1$-Lipschitz representative, which is
		bounded and vanishes at infinity. Moreover, there is a constant $C_N>0$, depending only on $N$, such that
		\begin{equation}\label{eq:Linfty}
			\norm{u}_\infty\leq C_N\norm{\nabla u}_2^{2/N}
			\qquad\text{and}\qquad
			\norm{u}_\infty^{N+2}\leq\frac{2^{N+2}}{|B_1|}\norm{u}_2^2 .
		\end{equation}
	\end{lemma}
	\begin{proof}
		Let $u\in\K$, let $(\zeta_\varepsilon)_{\varepsilon>0}$ be a family
		of standard mollifiers and $u_\varepsilon:=\zeta_\varepsilon*u$. Since
		$|\nabla u|\le1$ a.e. on $\R^N$, we have
		$|\nabla u_\varepsilon|=|\zeta_\varepsilon*\nabla u|\le1$ on $\R^N$, so
		that $u_\varepsilon$ is $1$-Lipschitz. Moreover, there are
		$\varepsilon_k\to0$ such that $u_{\varepsilon_k}\to u$ a.e. on $\R^N$ as
		$k\to\infty$. Hence $|u(x)-u(y)|\le|x-y|$ for all $x,y$ in a set of full
		measure, and $u$ coincides a.e. on $\R^N$ with a $1$-Lipschitz function.
		From now on $u$ denotes this representative. Since $u$ is continuous,
		it satisfies $\norm u_\infty=\sup_{\R^N}|u|$.
		
		Let $x_0\in\R^N$ with
		$\lambda:=|u(x_0)|>0$. Since $u$ is $1$-Lipschitz,
		$|u(x)|\ge|u(x_0)|-|x-x_0|\ge\lambda/2$ for $x\in B_{\lambda/2}(x_0)$,
		and therefore
		\begin{equation}\label{eq:ball-lower}
			\int_{B_{\lambda/2}(x_0)}|u|^{q}\dx
			\ \ge\ \Bigl(\frac\lambda2\Bigr)^{q}|B_1|\Bigl(\frac\lambda2\Bigr)^{N}
			=2^{-(N+q)}|B_1|\,\lambda^{N+q}\qquad\text{for }q\ge1.
		\end{equation}
		For $q=2$ this gives the second inequality in \eqref{eq:Linfty}.
		By the Sobolev
		inequality, there is $S_N>0$, depending only on $N$, such that
		$\norm{v}_{2^*}\le S_N\norm{\nabla v}_2$ for all $v\in X$, where
		$2^*:=2N/(N-2)$. Combining it
		with \eqref{eq:ball-lower} for $q=2^*$ we get
		\[
		\lambda^{N+2^*}\le2^{N+2^*}|B_1|^{-1}S_N^{2^*}\norm{\nabla u}_2^{2^*},
		\]
		which is the first inequality in \eqref{eq:Linfty} with
		$C_N:=2\bigl(|B_1|^{-1}S_N^{2^*}\bigr)^{1/(N+2^*)}$, because
		$2^*/(N+2^*)=2/N$. In particular, $u$ is bounded.
		
		We now show that $u$ vanishes at infinity. Let $x_0\in\R^N$ with
		$|x_0|>\norm u_\infty$ and $\lambda=|u(x_0)|>0$. Since
		$\lambda/2\le\norm u_\infty$, the ball $B_{\lambda/2}(x_0)$ is contained
		in $\{x\in\R^N:|x|\ge|x_0|-\norm u_\infty\}$, and \eqref{eq:ball-lower}
		with $q=2$ gives
		\[
		2^{-(N+2)}|B_1|\,|u(x_0)|^{N+2}
		\le\int_{\{|x|\ge|x_0|-\norm u_\infty\}}u^2\dx\to0\qquad\text{as }|x_0|\to\infty,
		\]
		because $u\in L^2(\R^N)$.
	\end{proof}
	Here and below $\norm{\cdot}_\infty$ denotes the essential supremum,
	which is finite on $\K$.
	
	\subsection{Decomposition of the logarithmic term}
	\label{sec:splitting}
	Fix $\delta\in(0,e^{-3/2})$ so small that
	\begin{equation}\label{eq:delta}
		-\log\delta^2-3>\max\Bigl\{0,\,-\omega-\frac{N}{N+2}\Bigr\}.
	\end{equation}
	The second restriction is used
	only in \eqref{eq:F1mass} below. Define the even functions $F_1,F_2\in \mathcal C^1(\R)$ by
	\[
	F_1(s)=\begin{cases}
		-\frac12s^2\log s^2,&0<|s|\leq\delta,\\
		-\frac12s^2(\log\delta^2+3)+2\delta|s|-\frac12\delta^2,
		&|s|>\delta,\\
		0,&s=0,
	\end{cases}
	\qquad F_2(s)=F_1(s)+\frac12s^2\log s^2.
	\]
	Then $F_2=0$ on $[-\delta,\delta]$, and for every $p\in(2,2^*)$,
	\begin{equation}\label{eq:F2growth}
		|F_2'(s)|\leq C_{\delta,p}|s|^{p-1},\qquad
		|F_2(s)|\leq C_{\delta,p}|s|^p.
	\end{equation}
	Moreover $F_2\ge0$: $F_2$ is even, $F_2(\delta)=F_2'(\delta)=0$, and
	$F_2''(s)=\log(s^2/\delta^2)>0$ for $s>\delta$.
	The function $F_1$ carries the whole singularity of the logarithm at
	zero. It satisfies $F_1(0)=F_1'(0)=0$ and, away from $s=0$ and
	$|s|=\delta$, $F_1''(s)=-\log s^2-3\geq-\log\delta^2-3$ for $0<|s|\le\delta$
	and $F_1''(s)=-\log\delta^2-3$ for $|s|>\delta$. Hence $F_1$ is convex,
	nondecreasing in $|s|$, $F_1(s)\geq-\frac12(\log\delta^2+3)s^2\ge0$, and
	\[
	0\le F_1(s)\le C_\delta\bigl(|s^2\log s^2|+s^2\bigr)\qquad(s\in\R).
	\]
	Set
	\begin{equation}\label{eq:splitting}
		A(u)=\int_{\R^N}F_1(u)\dx,\qquad
		B(u)=\int_{\R^N}F_2(u)\dx-\frac{\omega+1}{2}M(u),\qquad
		\Psi(u)=K(u)+A(u).
	\end{equation}
	Here $A$ is convex and lower semicontinuous on $X$ by Fatou's lemma, with
	values in $[0,+\infty]$, while $B\in \mathcal C^1(X,\R)$ by \eqref{eq:F2growth},
	with
	\[
	B'(u)[h]=\int_{\R^N}(F_2'(u)-(\omega+1)u)h\dx.
	\]
	The effective domain
	$D(\Psi)=\{\Psi<\infty\}$ is precisely $\D$: for $u\in\K$ the integral
	of $F_1(u)$ over $\{|u|>\delta\}$ is finite, and on $\{|u|\le\delta\}$
	one has $F_1(u)=\frac12|u^2\log u^2|$. In particular $\D$ is convex,
	and since $F_1-F_2=-\frac12s^2\log s^2$,
	\begin{equation}\label{eq:I-split}
		\I=\Psi-B\quad\text{on }\D,\qquad
		F_2'(s)-F_1'(s)-(\omega+1)s=s\log s^2-\omega s.
	\end{equation}
	Thus $\I$ is the sum of a convex lower semicontinuous functional $\Psi$
	and the $\mathcal C^1$ functional $-B$. The constraint set
	and the level $c_\omega$ do not depend on $\delta$.
	
	The same decomposition applies to the Pohozaev functional. Set
	\[
	F_0(s):=F_1(s)+\frac{(N+2)\omega+N}{2(N+2)}\,s^2\qquad(s\in\R).
	\]
	Since $-\frac{N+2}{2}s^2\log s^2=(N+2)(F_1-F_2)$, the functional
	\eqref{eq:P} reads
	\begin{equation}\label{eq:P-split}
		\Poh(u)=NK(u)+(N+2)\int_{\R^N}F_0(u)\dx-(N+2)\int_{\R^N}F_2(u)\dx
	\end{equation}
	for $u\in\D$, all terms being finite. The coefficient
	$\frac{(N+2)\omega+N}{2(N+2)}$ may be negative, but
	$F_1(s)\ge-\frac12(\log\delta^2+3)s^2$ and \eqref{eq:delta} give
	\begin{equation}\label{eq:F1mass}
		F_0(s)
		\ \ge\ \frac12\Bigl(-\log\delta^2-3+\omega+\frac{N}{N+2}\Bigr)s^2\ \ge\ 0
		\qquad(s\in\R).
	\end{equation}
	Moreover, if $u\in\K$ and $\int_{\R^N}F_0(u)\dx<\infty$, then
	$\int_{\R^N}F_1(u)\dx<\infty$ because $u\in L^2(\R^N)$, and hence
	$u\in\D$.
	
	\subsection{Weak solutions and regularity}\label{sec:regularity}
	
	Following \cite[Section 2.1]{BIMM}, for $\rho\in L^\infty_{\rm loc}(\R^N)$
	and a bounded domain $\Omega\subset\R^N$ we define
	\[
	I^\Omega_\rho(\psi):=\int_\Omega\Bigl(1-\sqrt{1-|\nabla\psi|^2}\Bigr)\dx
	-\int_\Omega\rho\,\psi\dx ,
	\]
	and, for $\varphi\in \mathcal C(\partial\Omega)$, the convex set
	\[
	\mathcal Y_\varphi(\Omega):=\bigl\{\psi\in W^{1,\infty}(\Omega):
	\ |\nabla\psi|\le1\text{ a.e. in }\Omega,\ \psi=\varphi\text{ on }\partial\Omega\bigr\}.
	\]
	If $\partial\Omega$ is not regular enough for the boundary condition to
	hold in the trace sense, it is understood as in
	\cite[Remark 2.9]{BIMM}. In that case, every $\psi\in\mathcal
	Y_\varphi(\Omega)$ extends continuously to $\overline\Omega$ with
	boundary datum $\varphi$. We say that $u$ \emph{minimizes $I_\rho$ on
		$\Omega$ with boundary value $\varphi$} if $u\in\mathcal
	Y_\varphi(\Omega)$ and
	\[
	I^\Omega_\rho(u)\le I^\Omega_\rho(\psi)\qquad\text{for each }
	\psi\in\mathcal Y_\varphi(\Omega),
	\]
	and that $u$ is a \emph{local minimizer for $I_\rho$} if it minimizes
	$I_\rho$ on each bounded domain $\Omega\subset\R^N$ with respect to the
	boundary value $\varphi=u|_{\partial\Omega}$.
	
	\begin{proposition}[{\cite[Proposition 2.10]{BIMM}}]\label{prop:regularity-input}
		Let $u\in\K$ and $\rho\in L^\infty(\R^N)$. Then $u$ is a weak solution of
		\eqref{eq:BIrho}
		in the sense of \cite[Definition~2.1]{BIMM} if and only if $u$ is a
		local minimizer for $I_\rho$. In this case,
		$u\in W^{2,q}_{\rm loc}(\R^N)$ for every $q\in[2,\infty)$ and
		$\norm{\nabla u}_\infty<1$.
	\end{proposition}
	
	Indeed, by Lemma~\ref{lem:bounded}, every $u\in\K$ is bounded and
	$1$-Lipschitz. Hence the growth condition of
	\cite[Proposition~2.10\,(i)]{BIMM}, namely
	\[
	|u(x)|\le c_1+|x|-h(x)\ \text{ on }\R^N,\qquad
	h(x)\to\infty\ \text{ and }\ \frac{h(x)}{|x|}\to0\ \text{ as }|x|\to\infty,
	\]
	holds with $h(x)=\sqrt{1+|x|}$ and $c_1=\norm u_\infty+1$, because
	$|x|-h(x)\ge-1$. This gives the equivalence and
	$u\in W^{2,q}_{\rm loc}(\R^N)$, and then the bound
	$\norm{\nabla u}_\infty<1$ follows from
	\cite[Proposition~2.10\,(ii)]{BIMM}, since $u$ and $\rho$ are bounded.
	In particular, by the remark following Definition~\ref{def:solution},
	a function $u\in\D$ is a finite-energy
	weak solution of \eqref{eq:main} if and only if it is a local minimizer
	for $I_\rho$ with $\rho=u\log u^2-\omega u$.
	
	\begin{lemma}[Regularity of weak solutions]\label{lem:regularity}
		Every finite-energy weak solution $u$ of \eqref{eq:main} satisfies
		$u\in \mathcal C^2(\R^N)$ and $\norm{\nabla u}_\infty<1$.
	\end{lemma}
	\begin{proof}
		By Proposition~\ref{prop:regularity-input}, $u\in W^{2,q}_{\rm loc}(\R^N)$ for every $q\in[2,\infty)$ and
		$\norm{\nabla u}_\infty<1$. By the Sobolev embedding,
		$u\in \mathcal C^{1,\alpha}_{\rm loc}(\R^N)$ for every $\alpha\in(0,1)$. The
		function $s\mapsto s\log s^2-\omega s$ is locally H\"older continuous on
		$\R$ with every exponent $\alpha\in(0,1)$, because its derivative
		$\log s^2+2-\omega$ belongs to $L^p_{\rm loc}(\R)$ for every $p<\infty$.
		Since $u$ is bounded and Lipschitz, it follows that
		$u\log u^2-\omega u\in \mathcal C^{0,\alpha}_{\rm loc}(\R^N)$ for every
		$\alpha\in(0,1)$. Moreover, the field $a:=\nabla u/\sqrt{1-|\nabla u|^2}$ satisfies $a=\nabla_p\phi(\nabla u)$, and the chain
		rule gives
		\[
		\diver a=\sum_{i,j=1}^Na_{ij}(\nabla u)\,\partial_{ij}u,\qquad
		a_{ij}(p):=\frac{\partial^2\phi}{\partial p_i\partial p_j}(p)
		=\frac{\delta_{ij}}{\sqrt{1-|p|^2}}+\frac{p_ip_j}{(1-|p|^2)^{3/2}} .
		\]
		Thus $u$ is a strong solution of the uniformly elliptic equation
		\[
		-\sum_{i,j=1}^Na_{ij}(\nabla u)\partial_{ij}u=u\log u^2-\omega u,
		\]
		whose
		coefficients $a_{ij}(\nabla u)$ and right-hand side are locally H\"older
		continuous. By the interior regularity of strong solutions
		\cite[Theorem~9.19]{GT}, $u\in \mathcal C^{2,\alpha}_{\rm loc}(\R^N)$ for every
		$\alpha\in(0,1)$. In particular, $u\in \mathcal C^2(\R^N)$.
	\end{proof}
	
	\subsection{The Pohozaev identity and the fibering map}\label{sec:fiber}
	We now prove the two
	identities derived formally in Section~\ref{sec:intro}. For the
	second identity see also \cite[Proposition~2.6]{BIMM}.
	Note that, by \eqref{eq:energy} and \eqref{eq:P}, every $w\in\D$
	satisfies
	\begin{equation}\label{eq:P-identity}
		N\,\I(w)=L(w)-\omega M(w)+\Poh(w)\qquad\text{and}\qquad
		(N+2)\,\I(w)=2K(w)+M(w)+\Poh(w).
	\end{equation}
	\begin{lemma}\label{lem:identities}
		Every finite-energy weak solution $u$ of \eqref{eq:main} satisfies
		\begin{align}
			T(u)&=L(u)-\omega M(u),\label{eq:testidentity}\\
			T(u)&=N\,\I(u),\label{eq:pohozaev}
		\end{align}
		and consequently $\Poh(u)=0$. In particular, every nonzero
		finite-energy weak solution belongs to $\M$.
	\end{lemma}
	\begin{proof}
		By Lemma~\ref{lem:regularity}, $u\in \mathcal C^2(\R^N)$ and
		$\norm{\nabla u}_\infty<1$. Hence the field
		$a:=\nabla u/\sqrt{1-|\nabla u|^2}$ is of class $\mathcal C^1$, and there is
		$C>0$ such that
		\begin{equation}\label{eq:field-bound}
			|a|\le C|\nabla u|\qquad\text{and}\qquad
			a\cdot\nabla u=\frac{|\nabla u|^2}{\sqrt{1-|\nabla u|^2}}\le C|\nabla u|^2
			\qquad\text{on }\R^N.
		\end{equation}
		In particular, $T(u)<\infty$. Let
		$G(s):=\frac12s^2\log s^2-\frac{\omega+1}{2}s^2$, so that
		$G'(s)=s\log s^2-\omega s$ and $\I(u)=K(u)-\int_{\R^N}G(u)\dx$. Since
		$u\in\D$, the functions $\phi(\nabla u)\le|\nabla u|^2$ and $G(u)$ are
		integrable. Fix
		$\eta\in \mathcal C_c^\infty(\R^N)$ with $0\le\eta\le1$, $\eta=1$ on $B_1$ and
		$\eta=0$ outside $B_2$, and put $\eta_R(x)=\eta(x/R)$. Then
		$\nabla\eta_R(x)=R^{-1}(\nabla\eta)(x/R)$ is supported in the annulus
		$A_R:=B_{2R}\setminus B_R$. Enlarging $C$ if necessary, we have
		\begin{equation}\label{eq:cutoff}
			|\nabla\eta_R(x)|\le\frac CR,\qquad |x|\,|\nabla\eta_R(x)|\le C
			\qquad\text{for }x\in\R^N\text{ and }R>0.
		\end{equation}
		We first prove \eqref{eq:testidentity}. The function $\eta_Ru$ belongs
		to $\mathrm{Lip}_c(\R^N)$, so it may be used in \eqref{eq:weak}, which
		gives
		\[
		\int_{\R^N}\eta_R\,a\cdot\nabla u\dx+\int_{\R^N}u\,a\cdot\nabla\eta_R\dx
		=\int_{\R^N}\eta_R\bigl(u^2\log u^2-\omega u^2\bigr)\dx .
		\]
		By \eqref{eq:field-bound} and \eqref{eq:cutoff}, the second term is
		bounded by
		\[
		C^2R^{-1}\int_{A_R}|u||\nabla u|\dx\le C^2R^{-1}\norm u_2\norm{\nabla u}_2\to0\quad\text{as }R\to\infty,
		\]
		while the first and the third converge to $T(u)$ and to
		$L(u)-\omega M(u)$ as $R\to\infty$ by dominated convergence. This
		proves \eqref{eq:testidentity}.
		
		We now turn to \eqref{eq:pohozaev}. Since $u\in \mathcal C^2(\R^N)$, the function
		$\eta_R\,x\cdot\nabla u$ belongs to
		$\mathcal C^1_c(\R^N)\subset\mathrm{Lip}_c(\R^N)$ and is therefore an admissible
		test function in \eqref{eq:weak}. Since
		$a=\nabla_p\phi(\nabla u)$, the chain rule gives
		$\partial_i(\phi(\nabla u))=\sum_ja_j\partial_{ij}u$, and hence
		\[
		a\cdot\nabla(x\cdot\nabla u)
		=\sum_ia_i\Bigl(\partial_iu+\sum_jx_j\partial_{ij}u\Bigr)
		=a\cdot\nabla u+x\cdot\nabla(\phi(\nabla u)) .
		\]
		Similarly,
		$\bigl(u\log u^2-\omega u\bigr)\,x\cdot\nabla u=x\cdot\nabla(G(u))$. Hence,
		testing \eqref{eq:weak} with $\eta_R\,x\cdot\nabla u$ yields
		\begin{equation}\label{eq:poh-step}
			\int_{\R^N}\eta_R\,a\cdot\nabla u\dx+\int_{\R^N}\eta_R\,x\cdot\nabla(\phi(\nabla u))\dx
			+\int_{\R^N}(x\cdot\nabla u)\,a\cdot\nabla\eta_R\dx
			=\int_{\R^N}\eta_R\,x\cdot\nabla(G(u))\dx .
		\end{equation}
		Both $\phi(\nabla u)$ and $G(u)$ belong to $\mathcal C^1(\R^N)$, and $\eta_Rx$ has compact
		support, so integrating by parts with
		$\diver(\eta_Rx)=N\eta_R+x\cdot\nabla\eta_R$ gives
		\[
		\int_{\R^N}\eta_R\,x\cdot\nabla f\dx=-N\int_{\R^N}\eta_Rf\dx
		-\int_{A_R}f\,x\cdot\nabla\eta_R\dx\qquad\text{for }f\in\{\phi(\nabla u),G(u)\}.
		\]
		Inserting this into \eqref{eq:poh-step} and collecting the terms
		supported in $A_R$, we get
		\begin{equation}\label{eq:poh-step2}
			\begin{aligned}
				&\int_{\R^N}\eta_R\,a\cdot\nabla u\dx-N\int_{\R^N}\eta_R\,\phi(\nabla u)\dx
				+N\int_{\R^N}\eta_R\,G(u)\dx\\
				&\quad=\int_{A_R}\bigl(\phi(\nabla u)-G(u)\bigr)\,x\cdot\nabla\eta_R\dx
				-\int_{A_R}(x\cdot\nabla u)\,(a\cdot\nabla\eta_R)\dx .
			\end{aligned}
		\end{equation}
		By \eqref{eq:field-bound} and \eqref{eq:cutoff}, the right-hand
		side of \eqref{eq:poh-step2} is bounded by
		\[
		C\int_{A_R}\bigl(\phi(\nabla u)+|G(u)|+C|\nabla u|^2\bigr)\dx\to0
		\qquad\text{as }R\to\infty,
		\]
		because $\phi(\nabla u)$, $G(u)$ and $|\nabla u|^2$ are integrable on $\R^N$. The left-hand
		side of \eqref{eq:poh-step2} converges by dominated convergence to
		\[
		T(u)-NK(u)+N\int_{\R^N}G(u)\dx
		=T(u)-N\,\I(u) .
		\]
		This proves \eqref{eq:pohozaev}.
		Finally, \eqref{eq:testidentity}, \eqref{eq:pohozaev} and
		\eqref{eq:P-identity} give $\Poh(u)=0$.
	\end{proof}
	
	The dilations $S_t$, $t>0$, are bounded linear operators on $X$
	which map $\D$ into itself, $S_1=\mathrm{id}$, and
	$t\mapsto S_tw$ is continuous into $X$ for every $w\in X$. The continuity
	follows from
	$\norm{S_tw}_X^2=t^N\norm{\nabla w}_2^2+t^{N+2}\norm{w}_2^2$ and the
	density of $\mathcal C_c^\infty(\R^N)$ in $X$. A change of
	variables gives
	\begin{equation}\label{eq:scaling}
		K(S_tu)=t^NK(u),\qquad M(S_tu)=t^{N+2}M(u),\qquad
		L(S_tu)=t^{N+2}\bigl(L(u)+2M(u)\log t\bigr).
	\end{equation}
	
	\begin{lemma}\label{lem:fiber}
		Let $u\in\D\setminus\{0\}$.
		\begin{enumerate}
			\item There exists a unique $t_u>0$ such that $S_{t_u}u\in\M$, and
			$t_u$ is the unique maximum point of $t\mapsto\I(S_tu)$ on
			$(0,\infty)$.
			\item If $\Poh(u)\le0$, then $t_u\le1$.
			\item If $u\in\M$, then
			\begin{equation}\label{eq:onM}
				2K(u)+M(u)=(N+2)\,\I(u)\qquad\text{and}\qquad L(u)-\omega M(u)=N\,\I(u).
			\end{equation}
		\end{enumerate}
	\end{lemma}
	\begin{proof}
		By \eqref{eq:energy}, \eqref{eq:P} and \eqref{eq:scaling}, for every
		$t>0$,
		\begin{equation}\label{eq:fiberderivative}
			\frac{d}{dt}\I(S_tu)=t^{N+1}h_u(t)\qquad\text{and}\qquad
			\Poh(S_tu)=t^{N+2}h_u(t),
		\end{equation}
		where
		\[
		h_u(t):=NK(u)\bigl(t^{-2}-1\bigr)+\Poh(u)-(N+2)M(u)\log t .
		\]
		Since $u\ne0$, we have $M(u)>0$ and $K(u)\ge\frac12\norm{\nabla u}_2^2>0$
		by \eqref{eq:kineticbounds}. Hence $h_u$ is strictly decreasing on
		$(0,+\infty)$, $h_u(t)\to+\infty$ as $t\to0^+$ and $h_u(t)\to-\infty$ as
		$t\to+\infty$. Thus $h_u$ has exactly one zero, which we denote by $t_u$,
		$h_u>0$ on $(0,t_u)$ and $h_u<0$ on $(t_u,+\infty)$.
		By \eqref{eq:fiberderivative}, $S_tu\in\M$ if and only if $t=t_u$,
		and $t_u$ is the unique maximum point of $t\mapsto\I(S_tu)$, which
		proves \textup{(i)}. Since $h_u(1)=\Poh(u)$, \textup{(ii)} follows.
		Finally, \textup{(iii)} follows from \eqref{eq:P-identity} and
		$\Poh(u)=0$.
	\end{proof}
	
	Lemma~\ref{lem:fiber} implies \eqref{eq:ground-level}. Indeed, for
	every $u\in\D\setminus\{0\}$ we have
	$\max_{t>0}\I(S_tu)=\I(S_{t_u}u)\ge c_\omega$, because $S_{t_u}u\in\M$,
	and if $u\in\M$, then $t_u=1$ and $\max_{t>0}\I(S_tu)=\I(u)$.
	
	\begin{lemma}\label{lem:positivelevel}
		The set $\M$ is nonempty, $0<c_\omega<\infty$ and
		$\inf_{u\in\M}K(u)>0$.
	\end{lemma}
	\begin{proof}
		Let $\varphi\in \mathcal C_c^\infty(\R^N)\setminus\{0\}$. Replacing $\varphi$ by
		$\varphi/\norm{\nabla\varphi}_\infty$, we may assume that
		$|\nabla\varphi|\le1$ on $\R^N$, so that $\varphi\in\K$. Since
		$\varphi$ is bounded with compact support and $s\mapsto s^2\log s^2$ is
		bounded on bounded sets, $\int_{\R^N}|\varphi^2\log\varphi^2|\dx<\infty$, that
		is, $\varphi\in\D\setminus\{0\}$. By Lemma~\ref{lem:fiber},
		$S_{t_\varphi}\varphi\in\M$. Therefore, $\M\ne\emptyset$ and, since
		$S_{t_\varphi}\varphi\in\D$,
		\[
		c_\omega\le\I(S_{t_\varphi}\varphi)<\infty .
		\]
		Now let $u\in\M$. Since $\Poh(u)=0$ and $F_0\ge0$ by
		\eqref{eq:F1mass}, the decomposition \eqref{eq:P-split} gives
		\begin{equation}\label{eq:K-F2}
			NK(u)\le(N+2)\int_{\R^N}F_2(u)\dx .
		\end{equation}
		As $u\ne0$ and $u\in L^2(\R^N)$, $\nabla u$ cannot vanish a.e. on
		$\R^N$, so $K(u)\ge\frac12\norm{\nabla u}_2^2>0$ by
		\eqref{eq:kineticbounds}. By \eqref{eq:K-F2}, $\int_{\R^N}F_2(u)\dx>0$. Since
		$F_2=0$ on $[-\delta,\delta]$, this is impossible if $|u|\le\delta$ on
		$\R^N$. Hence $\norm{u}_\infty>\delta$. Now \eqref{eq:Linfty} gives
		\[
		\delta<\norm{u}_\infty\le C_N\norm{\nabla u}_2^{2/N},
		\qquad\text{that is,}\qquad
		\norm{\nabla u}_2^2>\Bigl(\frac{\delta}{C_N}\Bigr)^N,
		\]
		and by \eqref{eq:kineticbounds} again,
		\[
		K(u)\ge\frac12\norm{\nabla u}_2^2\ge\frac12\Bigl(\frac{\delta}{C_N}\Bigr)^N>0 .
		\]
		Hence $\inf_{\M}K>0$. Finally, by
		\eqref{eq:onM}, every $u\in\M$ satisfies
		$(N+2)\,\I(u)=2K(u)+M(u)\ge2K(u)$, and taking the infimum over $\M$ gives
		$c_\omega\ge\frac{2}{N+2}\inf_{\M}K>0$.
		This completes the proof.
	\end{proof}
	
	\section{Compactness of minimizing sequences}\label{sec:compactness}
	Along the profiles of the decomposition below, the first two terms
	of $\Poh$ in \eqref{eq:P-split} are superadditive, while the last one is
	additive, see \eqref{eq:pd-K} and \eqref{eq:pd-F2}. Neither Lions' lemma
	nor a Brezis--Lieb type splitting is needed, in contrast with the profile
	decompositions in \cite{BIM,MZ}.
	
	\begin{proposition}[Profile decomposition]\label{prop:profile}
		Let $(u_n)\subset\K$ be bounded in $X$. Then, up to a subsequence,
		there exist an integer $k\ge0$, sequences
		$(y_n^i)_{n\in\mathbb N}\subset\R^N$ and functions
		$\tilde u_i\in\K\setminus\{0\}$, $1\le i\le k$, such that
		$|y_n^i-y_n^j|\to\infty$ for $i\ne j$,
		$u_n(\cdot+y_n^i)\to\tilde u_i$ weakly in $X$ and locally uniformly on
		$\R^N$ as $n\to\infty$,
		\begin{equation}\label{eq:pd-F2}
			\lim_{n\to\infty}\int_{\R^N}F_2(u_n)\dx=\sum_{i=1}^{k}
			\int_{\R^N}F_2(\tilde u_i)\dx,
		\end{equation}
		and, for every continuous function $f:\R\to[0,\infty)$,
		\begin{equation}\label{eq:pd-K}
			\liminf_{n\to\infty}K(u_n)\ge\sum_{i=1}^{k}K(\tilde u_i),\qquad
			\liminf_{n\to\infty}\int_{\R^N}f(u_n)\dx
			\ge\sum_{i=1}^{k}\int_{\R^N}f(\tilde u_i)\dx.
		\end{equation}
	\end{proposition}
	\begin{proof}
		We identify every element of $\K$ with its $1$-Lipschitz
		representative from Lemma~\ref{lem:bounded}. Let
		\[
		E_n:=\{x\in\R^N:|u_n(x)|>\delta\},
		\]
		where $\delta$ is fixed in \eqref{eq:delta}. Since $F_2=0$ on
		$[-\delta,\delta]$, we have $F_2(u_n)=0$ on $\R^N\setminus E_n$.
		
		We first cover $E_n$ by a bounded number of balls. Let
		$z_n^1,\dots,z_n^{m_n}\in E_n$ satisfy $|z_n^j-z_n^l|\ge\delta$ for
		$j\ne l$. Then the balls $B_{\delta/2}(z_n^j)$ are pairwise disjoint
		and, since $u_n$ is $1$-Lipschitz and $|u_n(z_n^j)|>\delta$, we have
		$|u_n|>\delta/2$ on $B_{\delta/2}(z_n^j)$. Hence
		\[
		M(u_n)\ge\sum_{j=1}^{m_n}\int_{B_{\delta/2}(z_n^j)}u_n^2\dx
		\ge m_n\,|B_1|\Bigl(\frac\delta2\Bigr)^{N+2}.
		\]
		Since $(u_n)$ is bounded in $X$, the numbers $m_n$ are bounded. Therefore, we
		may choose these points in such a way that their number $m_n$ is the
		largest possible. If $E_n=\emptyset$, then $m_n=0$. By the maximality
		of $m_n$, every point of $E_n$ has distance less than $\delta$ from
		some $z_n^j$, that is,
		\begin{equation}\label{eq:pd-cover}
			E_n\subset\bigcup_{j=1}^{m_n}B_\delta(z_n^j).
		\end{equation}
		Passing to a subsequence, we may assume that $m_n=m$ for every $n$.
		If $m=0$, then $E_n=\emptyset$ and $F_2(u_n)=0$ for every $n$.
		Thus \eqref{eq:pd-F2} and \eqref{eq:pd-K} hold with $k=0$,
		the latter by nonnegativity. We may therefore assume that $m\ge1$.
		Passing to a further subsequence, we may assume that,
		for all $j,l\in\{1,\dots,m\}$, either
		$\sup_n|z_n^j-z_n^l|<\infty$ or $|z_n^j-z_n^l|\to\infty$ as
		$n\to\infty$. We write $j\sim l$ in the first case, which defines an
		equivalence relation on $\{1,\dots,m\}$. Let $j_1,\dots,j_k$ be
		representatives of its equivalence classes and set
		$y_n^i:=z_n^{j_i}$ for $1\le i\le k$. Then
		$|y_n^i-y_n^j|\to\infty$ as $n\to\infty$ for $i\ne j$, and by \eqref{eq:pd-cover},
		\begin{equation}\label{eq:pd-cover2}
			E_n\subset\bigcup_{i=1}^{k}B_{R_0}(y_n^i)\quad\text{for every }n,
			\qquad\text{where }R_0:=\delta+\max_{j\sim l}\,\sup_n|z_n^j-z_n^l|.
		\end{equation}
		
		Next we find the profiles. Fix $i\in\{1,\dots,k\}$. The functions
		$u_n(\cdot+y_n^i)$ belong to $\K$, they are $1$-Lipschitz, bounded in
		$X$ and, by \eqref{eq:Linfty}, uniformly bounded on $\R^N$. By the
		Arzel\`a--Ascoli theorem and the weak closedness of $\K$ in $X$, up to
		a subsequence, there is $\tilde u_i\in\K$ such that
		$u_n(\cdot+y_n^i)\to\tilde u_i$ weakly in $X$ and locally uniformly on $\R^N$ as $n\to\infty$. Since $y_n^i\in E_n$, we get
		$|\tilde u_i(0)|=\lim_{n\to\infty}|u_n(y_n^i)|\ge\delta$, so
		$\tilde u_i\ne0$.
		
		We now prove \eqref{eq:pd-F2}. Let $R\ge R_0$. Since $|y_n^i-y_n^j|\to\infty$ for $i\ne j$,
		the balls $B_R(y_n^i)$, $1\le i\le k$, are pairwise disjoint for $n$
		large, and by \eqref{eq:pd-cover2} they cover $E_n$. Since
		$F_2(u_n)=0$ outside $E_n$ and $u_n(\cdot+y_n^i)\to\tilde u_i$
		uniformly on $B_R(0)$, we obtain
		\[
		\int_{\R^N}F_2(u_n)\dx
		=\sum_{i=1}^{k}\int_{B_R(0)}F_2\bigl(u_n(\cdot+y_n^i)\bigr)\dx
		\longrightarrow\sum_{i=1}^{k}\int_{B_R(0)}F_2(\tilde u_i)\dx
		\qquad\text{as }n\to\infty .
		\]
		The left-hand side does not depend on $R$, so the limit is the same
		for every $R\ge R_0$. Letting $R\to\infty$, we get \eqref{eq:pd-F2} by
		the monotone convergence theorem.
		
		Finally, fix $R>0$. For $n$ large, the balls $B_R(y_n^i)$ are
		pairwise disjoint, and since $\phi\ge0$, we obtain
		\begin{align*}
			\liminf_{n\to\infty}K(u_n)
			&\ge\liminf_{n\to\infty}\sum_{i=1}^{k}\int_{B_R(y_n^i)}\phi(\nabla u_n)\dx
			=\liminf_{n\to\infty}\sum_{i=1}^{k}
			\int_{B_R(0)}\phi\bigl(\nabla u_n(\cdot+y_n^i)\bigr)\dx\\
			&\ge\sum_{i=1}^{k}\int_{B_R(0)}\phi(\nabla\tilde u_i)\dx,
		\end{align*}
		where the last inequality holds because
		$w\mapsto\int_{B_R(0)}\phi(\nabla w)\dx$ is convex and lower
		semicontinuous, hence weakly lower semicontinuous, on $H^1(B_R(0))$.
		Letting $R\to\infty$, we obtain the first inequality in
		\eqref{eq:pd-K}. The same argument, with $\phi(\nabla u_n)$ replaced by
		$f(u_n)$ and with the uniform convergence on $B_R(0)$ in the last step,
		gives the second one.
	\end{proof}
	
	\begin{lemma}\label{lem:strong}
		Let $v_n,v\in\K$ with $v_n\rightharpoonup v$ in $X$,
		$K(v_n)\to K(v)$ and $M(v_n)\to M(v)$ as $n\to\infty$. Then $v_n\to v$ in $X$.
	\end{lemma}
	\begin{proof}
		For $u\in\K$ let $K_2(u):=K(u)-\frac12\norm{\nabla u}_2^2$.
		Since $b_1=\frac12$ in the expansion preceding \eqref{eq:Kseries}, the
		integrand of $K_2$ equals $\sum_{j\ge2}b_j|\nabla u|^{2j}$ on
		$\{|\nabla u|\le1\}$. Extended by $+\infty$ for $|p|>1$, it is a
		nonnegative, convex and lower semicontinuous function of $p=\nabla u$.
		Indeed, each $|p|^{2j}$ is convex, and the series converges uniformly
		on $\{|p|\le1\}$ since $\sum_{j\ge1}b_j=1$. Hence, as for $K$ in Section~\ref{sec:space}, $K_2$ is
		weakly lower semicontinuous on $X$. Therefore,
		\[
		\frac12\limsup_{n\to\infty}\norm{\nabla v_n}_2^2
		=\limsup_{n\to\infty}\bigl(K(v_n)-K_2(v_n)\bigr)\le K(v)-K_2(v)
		=\frac12\norm{\nabla v}_2^2\le\frac12\liminf_{n\to\infty}\norm{\nabla v_n}_2^2,
		\]
		which implies that $\norm{\nabla v_n}_2\to\norm{\nabla v}_2$ as $n\to\infty$. From $M(v_n)\to M(v)$, we also have
		$\norm{v_n}_2\to\norm v_2$. By $v_n\rightharpoonup v$ in $X$, we deduce that $v_n\rightarrow v$ in $X$.
	\end{proof}
	
	\begin{proof}[Proof of Theorem~\ref{thm:main}\textup{(i)}]
		Let $(u_n)\subset\M$ be a minimizing sequence. By \eqref{eq:onM} and \eqref{eq:kineticbounds}, the sequence $(u_n)$ is bounded
		in $X$. Passing to a subsequence, we apply Proposition~\ref{prop:profile}. By \eqref{eq:K-F2} and
		Lemma~\ref{lem:positivelevel},
		\[
		(N+2)\int_{\R^N}F_2(u_n)\dx\ge NK(u_n)\ge N\inf_{\M}K>0,
		\]
		so that $k\ge1$ by \eqref{eq:pd-F2}. Since $\Poh(u_n)=0$, we infer from
		\eqref{eq:pd-K} with $f=F_0$, \eqref{eq:P-split} and
		\eqref{eq:pd-F2} that
		\begin{align*}
			&\sum_{i=1}^{k}\Bigl(NK(\tilde u_i)+(N+2)\int_{\R^N}F_0(\tilde u_i)\dx\Bigr)\\*
			&\quad{}\le\liminf_{n\to\infty}\Bigl(NK(u_n)+(N+2)\int_{\R^N}F_0(u_n)\dx\Bigr)\\*
			&\quad{}=(N+2)\lim_{n\to\infty}\int_{\R^N}F_2(u_n)\dx
			=(N+2)\sum_{i=1}^{k}\int_{\R^N}F_2(\tilde u_i)\dx<\infty .
		\end{align*}
		Since $F_0\ge0$, we get $\int_{\R^N}F_0(\tilde u_i)\dx<\infty$ and
		hence $\tilde u_i\in\D$ for every $i$, as observed after
		\eqref{eq:F1mass}. Thus $\Poh(\tilde u_i)$ is well defined
		and, by \eqref{eq:P-split}, the preceding inequality reads
		$\sum_{i=1}^{k}\Poh(\tilde u_i)\le0$. Choose $i_0\in\{1,\dots,k\}$ with
		$\Poh(\tilde u_{i_0})\le0$, and set $u=\tilde u_{i_0}$,
		$y_n=y_n^{i_0}$. Since $K$ and $M$ are weakly lower semicontinuous and
		$u_n(\cdot+y_n)\rightharpoonup u$ in $X$ as $n\to\infty$, \eqref{eq:onM} gives
		\[
		2K(u)+M(u)\le\lim_{n\to\infty}\bigl(2K(u_n)+M(u_n)\bigr)
		=(N+2)\lim_{n\to\infty}\I(u_n)=(N+2)c_\omega .
		\]
		Since $u\in\D\setminus\{0\}$ and $\Poh(u)\le0$, Lemma~\ref{lem:fiber}\textup{(ii)}
		gives $t:=t_u\le1$. As $S_tu\in\M$, \eqref{eq:onM} and \eqref{eq:scaling} yield
		\[
		(N+2)c_\omega\le(N+2)\,\I(S_tu)=2t^NK(u)+t^{N+2}M(u)\le2K(u)+M(u)\le(N+2)c_\omega .
		\]
		Then $t=1$,
		$u\in\M$ and $\I(u)=c_\omega$, that is, $u$ is a minimizer
		of $\I$ on $\M$. Moreover, $2K(u_n)+M(u_n)\to2K(u)+M(u)$ as $n\to\infty$. Since $K$ and
		$M$ are weakly lower semicontinuous, this implies
		$K(u_n)\to K(u)$ and $M(u_n)\to M(u)$, and
		Lemma~\ref{lem:strong} gives $u_n(\cdot+y_n)\to u$ in $X$ as $n\to\infty$.
	\end{proof}
	
	\section{Minimizers are critical points and weak solutions}\label{sec:criticality}
	
	We first prove an abstract result on constrained minimizers. It
	requires neither a manifold structure
	of the constraint nor the differentiability of $\Psi$.
	
	\begin{theorem}
		\label{thm:abstract}
		Let $E$ be a normed space and let
		\[
		I=\Psi-\Phi,
		\]
		where $\Psi:E\to(-\infty,+\infty]$ is convex and $\Phi\in \mathcal C^1(E,\R)$. Set
		$D(\Psi):=\{u\in E:\Psi(u)<+\infty\}$. Let $(S_t)_{t>0}$ be a family of
		linear operators on $E$ with $S_1=\mathrm{id}$, let
		$\mathcal M\subset D(\Psi)\setminus\{0\}$, and let $u_0\in\mathcal M$
		satisfy $I(u_0)=\inf_{\mathcal M}I$. Suppose that:
		\begin{enumerate}[label=\textup{(A\arabic*)}]
			\item[\textup{(S)}] $S_t(D(\Psi))\subset D(\Psi)$ for every
			$t>0$ and, for every $w\in D(\Psi)$, $S_tw\to w$ in $E$ and
			$\Psi(S_tw)\to\Psi(w)$ as $t\to1$;
			\item\label{A1} for every $u\in D(\Psi)\setminus\{0\}$, there exists a
			unique $t_u>0$ such that $S_{t_u}u\in\mathcal M$, and
			$I(S_tu)\le I(S_{t_u}u)$ for every $t>0$;
			\item\label{A2} for every $v\in D(\Psi)$,
			$t_{(1-\tau)u_0+\tau v}\to1$ as $\tau\to0^+$.
		\end{enumerate}
		Then $u_0$ is a critical point of $I$ in the sense of Szulkin \cite{Sz}, namely
		\begin{equation}\label{eq:abstract-VI}
			\Psi(v)-\Psi(u_0)-\Phi'(u_0)[v-u_0]\ge0\qquad\text{for every }v\in E.
		\end{equation}
	\end{theorem}
	\begin{proof}
		Let $v\in E$. If $v\notin D(\Psi)$, the left-hand side of
		\eqref{eq:abstract-VI} equals $+\infty$ and there is nothing to prove,
		so we may assume that $v\in D(\Psi)$. For $\tau\in(0,1)$ put
		$v_\tau:=(1-\tau)u_0+\tau v$. Since the effective domain of a convex
		function is convex, $v_\tau\in D(\Psi)$, and since $v_\tau\to u_0\ne0$
		as $\tau\to0^+$, we have $v_\tau\ne0$ for $\tau>0$ small. For such
		$\tau$ we set $t_\tau:=t_{v_\tau}$ and
		$w_\tau:=S_{t_\tau}v_\tau\in\mathcal M$, which is possible by \ref{A1}.
		As $u_0\in\mathcal M$ and $S_1u_0=u_0$, the uniqueness in \ref{A1}
		gives $t_{u_0}=1$, and hence
		\begin{equation}\label{eq:fiber-max-u0}
			I(S_tu_0)\le I(u_0)\qquad\text{for every }t>0 .
		\end{equation}
		By the linearity of $S_{t_\tau}$ we can write
		\[
		w_\tau=(1-\tau)S_{t_\tau}u_0+\tau S_{t_\tau}v
		=S_{t_\tau}u_0+\tau h_\tau,\qquad\text{where }h_\tau:=S_{t_\tau}(v-u_0).
		\]
		The numbers $\Psi(S_{t_\tau}u_0)$ and $\Psi(S_{t_\tau}v)$ are finite by
		\textup{(S)}, so the convexity of $\Psi$ yields
		\begin{equation}\label{eq:conv-step}
			\Psi(w_\tau)\le(1-\tau)\Psi(S_{t_\tau}u_0)+\tau\Psi(S_{t_\tau}v).
		\end{equation}
		On the other hand, applying the mean value theorem to the function
		$s\mapsto\Phi(S_{t_\tau}u_0+s\tau h_\tau)$, which belongs to $\mathcal C^1([0,1])$
		because $\Phi\in \mathcal C^1(E,\R)$, we find
		$\theta_\tau\in(0,1)$ such that
		\begin{equation}\label{eq:Phi-step}
			\Phi(w_\tau)=\Phi(S_{t_\tau}u_0)
			+\tau\Phi'\bigl(S_{t_\tau}u_0+\theta_\tau\tau h_\tau\bigr)[h_\tau].
		\end{equation}
		Subtracting \eqref{eq:Phi-step} from \eqref{eq:conv-step}, we obtain
		\[
		I(w_\tau)\le I(S_{t_\tau}u_0)+\tau\Bigl(\Psi(S_{t_\tau}v)
		-\Psi(S_{t_\tau}u_0)
		-\Phi'\bigl(S_{t_\tau}u_0+\theta_\tau\tau h_\tau\bigr)[h_\tau]\Bigr).
		\]
		Since $w_\tau\in\mathcal M$, the minimality of $u_0$ gives
		$I(u_0)\le I(w_\tau)$, while $I(S_{t_\tau}u_0)\le I(u_0)$ by
		\eqref{eq:fiber-max-u0}. Because $I(u_0)$ is finite, dividing by
		$\tau>0$ we arrive at
		\begin{equation}\label{eq:abstract-key}
			\Psi(S_{t_\tau}v)-\Psi(S_{t_\tau}u_0)
			-\Phi'\bigl(S_{t_\tau}u_0+\theta_\tau\tau h_\tau\bigr)[h_\tau]\ge0
		\end{equation}
		for all $\tau>0$ small. Now let $\tau\to0^+$. By \ref{A2}, $t_\tau\to1$,
		so \textup{(S)} implies that $S_{t_\tau}u_0\to u_0$ and
		$h_\tau=S_{t_\tau}v-S_{t_\tau}u_0\to v-u_0$ in $E$. In particular $(h_\tau)$ is bounded and
		$S_{t_\tau}u_0+\theta_\tau\tau h_\tau\to u_0$, so the continuity of $\Phi'$
		gives $\Phi'(S_{t_\tau}u_0+\theta_\tau\tau h_\tau)[h_\tau]\to
		\Phi'(u_0)[v-u_0]$. Moreover, \textup{(S)} gives
		$\Psi(S_{t_\tau}v)\to\Psi(v)$ and $\Psi(S_{t_\tau}u_0)\to\Psi(u_0)$.
		Letting $\tau\to0^+$ in \eqref{eq:abstract-key}, we obtain
		\eqref{eq:abstract-VI}.
	\end{proof}
	
	\begin{remark}\label{rem:abstract}
		Theorem~\ref{thm:abstract} is a variant of \cite[Theorem~3.2]{LMZ} and
		\cite[Lemma~A.1]{MZ} for linear transformations $S_t$. It requires
		neither a representation $I(S_tu)=\alpha(t)\Psi(u)-Q(t,u)$ of the fiber
		maps nor the nondegeneracy condition \textup{(A3)} of
		\cite[Theorem~3.2]{LMZ}, neither the semigroup property of $(S_t)$ nor
		the homogeneity of the convex part used in \cite[Lemma~A.1]{MZ}, and
		neither the lower semicontinuity of $\Psi$ nor the completeness of $E$.
		On the other hand, \cite[Theorem~3.2]{LMZ} also allows nonlinear
		transformations.
		Linearity of $S_t$ preserves the comparison segment and
		identifies the direction $h_\tau$ in \eqref{eq:Phi-step}. Convexity
		of $\Psi$ keeps the segment in its effective domain and gives
		\eqref{eq:conv-step}.
	\end{remark}
	
	\begin{proposition}\label{prop:VItoPDE}
		Every minimizer $u$ of $\I$ on $\M$ is a critical point of
		$\I=\Psi-B$ in the sense of Szulkin \cite{Sz}, namely
		\begin{equation}\label{eq:VI}
			\Psi(v)-\Psi(u)-B'(u)[v-u]\geq0
			\qquad\text{for all }v\in X.
		\end{equation}
		Moreover, every $u\in\D$ which satisfies \eqref{eq:VI} is a
		finite-energy weak solution of \eqref{eq:main}.
	\end{proposition}
	\begin{proof}
		Let $u_0\in\M$ satisfy $\I(u_0)=c_\omega$. To prove \eqref{eq:VI}
		for $u=u_0$, we apply Theorem~\ref{thm:abstract} with $E=X$, $\Psi=K+A$ and $\Phi=B$,
		where $A$ and $B$ are given by \eqref{eq:splitting}, $I=\I$,
		the dilations $S_t$ and $\mathcal M=\M$. By Section~\ref{sec:splitting}, $\Psi:X\to[0,+\infty]$ is convex with
		$D(\Psi)=\D$, $\Phi=B\in \mathcal C^1(X,\R)$, and $I=\Psi-\Phi$ coincides with $\I$
		(extended by $+\infty$ outside $\D$). By definition
		$\M\subset\D\setminus\{0\}$, and $\I(u_0)=c_\omega=\inf_{\M}\I$. As noted
		in Section~\ref{sec:fiber}, each $S_t$ is linear with $S_1=\mathrm{id}$,
		$S_t(\D)\subset\D$ for every $t>0$, and $t\mapsto S_tw$ is continuous
		into $X$ for every $w\in X$.
		
		To verify \textup{(S)}, let $w\in\D$. By
		\eqref{eq:I-split}, $\Psi(S_tw)=\I(S_tw)+B(S_tw)$ for $t>0$. The first
		term is continuous in $t$ by \eqref{eq:scaling}, and so is the second
		one, because $B\in \mathcal C^1(X,\R)$ and $t\mapsto S_tw$ is continuous into
		$X$. Hence $\Psi(S_tw)\to\Psi(w)$ as $t\to1$, and \textup{(S)}
		holds.
		Hypothesis \ref{A1} is Lemma~\ref{lem:fiber}\textup{(i)}.
		
		It remains to verify \ref{A2}. Let $v\in\D$ and
		$v_\tau=(1-\tau)u_0+\tau v$ for $\tau\in(0,1)$. Then $v_\tau\in\D$,
		$v_\tau\to u_0$ in $X$ as $\tau\to0^+$, and $v_\tau\ne0$ for $\tau>0$ small. Since $K$
		is convex and lower semicontinuous on $X$ and $K(v)<\infty$,
		\[
		K(u_0)\le\liminf_{\tau\to0^+}K(v_\tau)\le\limsup_{\tau\to0^+}K(v_\tau)
		\le\limsup_{\tau\to0^+}\bigl((1-\tau)K(u_0)+\tau K(v)\bigr)=K(u_0),
		\]
		that is, $K(v_\tau)\to K(u_0)$. The same argument, applied to the
		convex lower semicontinuous functional $A$ and using $A(v)<\infty$,
		gives $A(v_\tau)\to A(u_0)$. Since $M$ and $w\mapsto\int_{\R^N}F_2(w)\dx$ are continuous on $X$,
		it follows from \eqref{eq:P-split} that $M(v_\tau)\to M(u_0)$ and
		$\Poh(v_\tau)\to\Poh(u_0)$ as $\tau\to0^+$. Consequently, with $h_u$ as in
		\eqref{eq:fiberderivative}, we have
		\begin{equation}\label{eq:h-conv}
			h_{v_\tau}(t)\longrightarrow h_{u_0}(t)\qquad\text{as }\tau\to0^+,
			\quad\text{for every }t>0 .
		\end{equation}
		Since $u_0\in\M$, Lemma~\ref{lem:fiber} gives $t_{u_0}=1$, so
		$h_{u_0}(1)=0$. Fix $\varepsilon\in(0,1)$. As $h_{u_0}$ is strictly
		decreasing, $h_{u_0}(1-\varepsilon)>0>h_{u_0}(1+\varepsilon)$, and by
		\eqref{eq:h-conv} there is $\tau_\varepsilon>0$ such that, for every
		$\tau\in(0,\tau_\varepsilon)$, $v_\tau\ne0$ and
		\[
		h_{v_\tau}(1-\varepsilon)>0>h_{v_\tau}(1+\varepsilon).
		\]
		Since $h_{v_\tau}$ is strictly decreasing on $(0,+\infty)$ and vanishes
		exactly at $t_{v_\tau}$, we get
		$t_{v_\tau}\in(1-\varepsilon,1+\varepsilon)$ for every
		$\tau\in(0,\tau_\varepsilon)$. Since $\varepsilon\in(0,1)$ is arbitrary,
		$t_{v_\tau}\to1$ as $\tau\to0^+$, which is \ref{A2}.
		
		All hypotheses of Theorem~\ref{thm:abstract} are satisfied, and
		\eqref{eq:VI} holds for $u=u_0$.
		
		Let now $u\in\D$ satisfy \eqref{eq:VI}, and put
		$\rho:=u\log u^2-\omega u$. By the remark following
		Proposition~\ref{prop:regularity-input}, it suffices to show that $u$
		is a local minimizer for $I_\rho$. Since $u\in\D$, Lemma~\ref{lem:bounded} shows that $u$ is bounded and
		$1$-Lipschitz on $\R^N$. Hence, $\rho\in L^\infty(\R^N)$.
		
		We claim that, for every $v\in\K$ which coincides with $u$
		outside a bounded set $G\subset\R^N$,
		\begin{equation}\label{eq:compact-VI}
			K(v)-K(u)\ \ge\ \int_{\R^N}\rho\,(v-u)\dx .
		\end{equation}
		Such a $v$ belongs to $\D$. Indeed, $|v^2\log v^2|=|u^2\log u^2|$ on
		$\R^N\setminus G$, while on $G$ the function $v$ is bounded by
		Lemma~\ref{lem:bounded}, so that $|v^2\log v^2|$ is bounded on the
		bounded set $G$. For $\tau\in(0,1)$ we take $u+\tau(v-u)$ in
		\eqref{eq:VI}. Since $K$ is convex,
		$K(u+\tau(v-u))-K(u)\le\tau\bigl(K(v)-K(u)\bigr)$, and after division
		by $\tau$ we get
		\[
		K(v)-K(u)+\int_{\R^N}\frac{F_1\bigl(u+\tau(v-u)\bigr)-F_1(u)}{\tau}\dx
		\ \ge\ \int_{\R^N}\bigl(F_2'(u)-(\omega+1)u\bigr)(v-u)\dx .
		\]
		By the mean value theorem, the integrand on the left is bounded by
		$\max\{|F_1'(r)|:|r|\le\norm u_\infty+\norm v_\infty\}\,|v-u|$, which
		is integrable because it is bounded and vanishes outside $G$. Moreover, it
		converges to $F_1'(u)(v-u)$ as $\tau\to0^+$.
		Letting $\tau\to0^+$ by dominated convergence and using
		\eqref{eq:I-split}, we obtain \eqref{eq:compact-VI}.
		
		Fix a bounded domain $\Omega\subset\R^N$ and
		$\psi\in\mathcal Y_{u|_{\partial\Omega}}(\Omega)$. By
		\cite[Remark~2.9]{BIMM}, $\psi$ extends continuously to
		$\overline\Omega$ and equals $u$ on $\partial\Omega$. Define
		\[
		v(x):=\begin{cases}
			\psi(x),&x\in\Omega,\\
			u(x),&x\notin\Omega.
		\end{cases}
		\]
		We claim that $v$ is globally $1$-Lipschitz. Indeed, if the segment
		$[x,y]$ is contained in $\Omega$, the bound $|\nabla\psi|\le1$
		gives $|v(x)-v(y)|\le|x-y|$. Otherwise, let $a$ and $b$ be the
		first and last points of $[x,y]\cap\Omega^c$, ordered from $x$ to
		$y$. Using the local $1$-Lipschitz continuity of $\psi$, its
		boundary values, and the global $1$-Lipschitz continuity of $u$, we get
		\[
		\begin{aligned}
			|v(x)-v(y)|
			&\le |v(x)-u(a)|+|u(a)-u(b)|+|u(b)-v(y)|\\
			&\le |x-a|+|a-b|+|b-y|=|x-y|.
		\end{aligned}
		\]
		Thus $v-u$ is Lipschitz and compactly supported in $\overline\Omega$,
		so $v-u\in H^1(\R^N)$ and $v\in\K$. The locality of weak gradients
		also gives $\nabla v=\nabla u$ a.e. on $\Omega^c$. Applying
		\eqref{eq:compact-VI} therefore yields
		\[
		I^\Omega_\rho(\psi)-I^\Omega_\rho(u)
		=K(v)-K(u)-\int_\Omega\rho\,(\psi-u)\dx\ge0.
		\]
		Since $\Omega$ and $\psi$ were arbitrary, $u$ is a local minimizer
		for $I_\rho$.
	\end{proof}
	
	\section{Ground states and the sharp inequality at a fixed frequency}\label{sec:symmetry}
	
	\begin{lemma}[Rearrangement]\label{lem:rearrangement}
		If $u\in\D$ and $u^*$ is the Schwarz rearrangement of $|u|$, then
		$u^*\in\D$, $M(u^*)=M(u)$, $L(u^*)=L(u)$ and $K(u^*)\leq K(u)$.
		If $u\in\M$ is a minimizer of $\I$ on $\M$, then $u^*$ is a
		nonnegative radial nonincreasing minimizer of $\I$ on $\M$, and $K(u^*)=K(u)$.
	\end{lemma}
	\begin{proof}
		Since $u\in L^2(\R^N)$, the rearrangement $u^*$ is well defined. It is
		nonnegative, radial and radially nonincreasing. The functions
		$s\mapsto s^2$, $F_1$ and $F_2$ are even, vanish at $0$ and are
		nondecreasing on $[0,\infty)$, so the rearrangement preserves their
		integrals \cite[Section~3.3 and Theorem~1.13]{LL}:
		\[
		\begin{gathered}
			M(u^*)=M(u),\\
			\int_{\R^N}F_1(u^*)\dx=\int_{\R^N}F_1(u)\dx<\infty,\qquad
			\int_{\R^N}F_2(u^*)\dx=\int_{\R^N}F_2(u)\dx<\infty .
		\end{gathered}
		\]
		Since $F_2-F_1=\frac12s^2\log s^2$, it follows that $L(u^*)=L(u)$. Moreover, $u$ is bounded and
		$|\nabla|u||=|\nabla u|\le1$ a.e. on $\R^N$, so $|u|\in W^{1,2j}(\R^N)$
		for every integer $j\ge1$, and the P\'olya--Szeg\H{o} inequality
		\cite[Lemma~1]{Ta} gives $\norm{\nabla u^*}_{2j}\le\norm{\nabla u}_{2j}$.
		Hence, by \eqref{eq:Kseries},
		\begin{equation}\label{eq:PS}
			\int_{\R^N}\sum_{j\ge1}b_j|\nabla u^*|^{2j}\dx
			\le\sum_{j\ge1}b_j\int_{\R^N}|\nabla u|^{2j}\dx=K(u)<\infty .
		\end{equation}
		Since the series $\sum_{j\ge1}b_jz^j$ diverges for $z>1$,
		\eqref{eq:PS} forces $|\nabla u^*|\le1$ a.e. on $\R^N$. Then
		$u^*\in\K$, and $u^*\in\D$ because
		$|s^2\log s^2|=2|F_2(s)-F_1(s)|\le2\bigl(F_1(s)+F_2(s)\bigr)$ and the
		integrals of $F_1(u^*)$ and $F_2(u^*)$ are finite. Finally, \eqref{eq:Kseries}
		and \eqref{eq:PS} give $K(u^*)\le K(u)$.
		
		Let now $u\in\M$ be a minimizer, so that $\Poh(u)=0$ and
		$2K(u)+M(u)=(N+2)c_\omega$ by \eqref{eq:onM}. Since $M$ and $L$ are preserved
		and $K$ does not increase, we have $\Poh(u^*)\le\Poh(u)=0$. Moreover $M(u^*)=M(u)>0$, so
		$u^*\in\D\setminus\{0\}$, and Lemma~\ref{lem:fiber}\textup{(ii)} gives
		$t:=t_{u^*}\le1$. By \eqref{eq:onM} and \eqref{eq:scaling},
		\[
		\begin{aligned}
			(N+2)c_\omega&\le(N+2)\,\I(S_tu^*)=2t^NK(u^*)+t^{N+2}M(u^*)\\
			&\le2K(u^*)+M(u^*)\le2K(u)+M(u)=(N+2)c_\omega .
		\end{aligned}
		\]
		Hence all these inequalities are equalities, so that $t=1$ and
		$K(u^*)=K(u)$. Thus, $u^*\in\M$ and $\I(u^*)=c_\omega$, that is, $u^*$
		is a minimizer.
	\end{proof}
	
	\begin{lemma}\label{lem:positive}
		Let $u$ be a nonzero finite-energy weak solution of \eqref{eq:main}
		which is nonnegative, radial and radially nonincreasing, and write
		$u(x)=U(|x|)$. Then $U\in \mathcal C^2([0,\infty))$, $U(r)>0$ for every
		$r\geq0$, and $U'(r)<0$ for every $r>0$.
	\end{lemma}
	\begin{proof}
		By Lemma~\ref{lem:regularity}, $u\in \mathcal C^2(\R^N)$ and
		$\norm{\nabla u}_\infty<1$. Hence $U\in \mathcal C^2([0,\infty))$, $U'(0)=0$,
		$|U'|\le\norm{\nabla u}_\infty<1$ on $[0,\infty)$, and $U'\le0$ by
		assumption. Set
		\[
		V:=\frac{U'}{\sqrt{1-(U')^2}}\in \mathcal C^1([0,\infty)),
		\]
		and recall that $g(s)=s\log s^2-\omega s$.
		Then $V\le0$, $U'=V/\sqrt{1+V^2}$, and \eqref{eq:main} reads
		\begin{equation}\label{eq:radialsystem}
			U'=\frac{V}{\sqrt{1+V^2}},\qquad
			V'=-\frac{N-1}{r}V-g(U)\qquad(r>0).
		\end{equation}
		We first prove that $U>0$ on $[0,\infty)$. Suppose that
		$U(\bar r)=0$ for some $\bar r>0$. Since $U\ge0$ and
		$U\in \mathcal C^1([0,\infty))$, we get $U'(\bar r)=0$, that is, $V(\bar r)=0$.
		Hence the function
		\[
		m:=U-V=U+|V|\in \mathcal C^1((0,\infty))
		\]
		satisfies $m\ge0$ and $m(\bar r)=0$. Let
		\[
		\mu(t):=t(1-\log t)\qquad(0<t<1).
		\]
		Then $\mu$ is increasing and $\mu(t)\ge t$ on $(0,1)$. Although $g$ is
		not Lipschitz continuous near $0$, it satisfies $g(0)=0$ and
		\begin{equation}\label{eq:loglip}
			|g(s)|\le|s|\bigl(2\bigl|\log|s|\bigr|+|\omega|\bigr)
			\le(2+|\omega|)\,\mu(|s|)\qquad(0<|s|<1).
		\end{equation}
		Fix $r_1\in(0,\bar r)$. Since $|U'|\le|V|$, \eqref{eq:radialsystem} and
		\eqref{eq:loglip} give, at every $r\in[r_1,\bar r]$ with $0<m(r)<1$,
		\begin{equation}\label{eq:osgood}
			|m'(r)|\le|V(r)|+\frac{N-1}{r_1}|V(r)|+|g(U(r))|\le C\mu(m(r)),
			\qquad\text{where }C:=3+|\omega|+\frac{N-1}{r_1}.
		\end{equation}
		Here we used $0\le U\le m$, $|V|\le m\le\mu(m)$ and the monotonicity of
		$\mu$. Suppose that $m$ does not vanish identically on $[r_1,\bar r]$. By
		continuity there are $r_1\le s_1<s_2\le\bar r$ with $m(s_2)=0$ and
		$0<m<1$ on $[s_1,s_2)$. On this interval the function
		$\log(1-\log m)$ is of class $\mathcal C^1$, and by \eqref{eq:osgood} its
		derivative $-m'/\mu(m)$ is bounded by $C$. Hence $\log(1-\log m)$ is
		bounded on $[s_1,s_2)$, which contradicts $m(r)\to0$ as
		$r\uparrow s_2$. Therefore $m\equiv0$ on $[r_1,\bar r]$. Since
		$r_1\in(0,\bar r)$ was arbitrary and $U$ is nonnegative and
		nonincreasing, we get $U\equiv0$ on $(0,\infty)$, and $u\equiv0$ by
		continuity, which is excluded by assumption. Hence $U>0$
		on $(0,\infty)$, and $U(0)\ge U(1)>0$ because $U$ is nonincreasing.
		
		Finally, suppose that $U'(\bar r)=0$ for some $\bar r>0$. Since
		$U'\le0$ on $[0,\infty)$, $\bar r$ is a maximum point of $U'$, so
		$U''(\bar r)=0$, that is, $V(\bar r)=V'(\bar r)=0$. The second
		equation in \eqref{eq:radialsystem} gives $g(U(\bar r))=0$, and since
		$U(\bar r)>0$, $U(\bar r)=e^{\omega/2}$. Thus $(U,V)$ and the
		constant pair $(e^{\omega/2},0)$ are solutions of
		\eqref{eq:radialsystem} with values in $(0,\infty)\times\R$ which
		coincide at $\bar r$. Since $g\in \mathcal C^1((0,\infty))$, the right-hand side
		of \eqref{eq:radialsystem} is locally Lipschitz continuous with respect
		to $(U,V)\in(0,\infty)\times\R$, and the uniqueness theorem for the
		Cauchy problem gives $U\equiv e^{\omega/2}$ on $(0,\infty)$,
		which contradicts $U(r)\to0$ as $r\to\infty$ from Lemma~\ref{lem:bounded}.
		Thus $U'<0$ on $(0,\infty)$.
	\end{proof}
	
	We next recall the equality case of the P\'olya--Szeg\H{o}
	inequality in the quantitative form of Burchard and Ferone
	\cite{BF}. For a nonnegative $z\in X$ with Schwarz rearrangement
	$z^*$ we set
	\begin{equation}\label{def:Cz*}
		C_{z^*}:=\bigl\{x:\ 0<z^*(x)<\operatorname*{ess\,sup}z^*,
		\ \nabla z^*(x)=0\bigr\},
	\end{equation}
	and we denote by $\chi_{C_{z^*}}$ the characteristic function of
	$C_{z^*}$.
	
	\begin{lemma}[{\cite[Theorem 1.1]{BF}}]\label{lem:BF}
		Let $z\in X$ be nonnegative and let $z^*$ be its Schwarz
		rearrangement. If $\norm{\nabla z}_2=\norm{\nabla z^*}_2$, then
		there exists $y\in\R^N$ such that
		\begin{equation}\label{eq:BF}
			\norm{z-z^*(\cdot-y)}_2
			\le K_N\,\norm{z}_2^{1-1/N}\,\norm{z^*\chi_{C_{z^*}}}_2^{1/N},
		\end{equation}
		where $K_N>0$ depends only on $N$. In particular, if
		$|C_{z^*}|=0$, then $z=z^*(\cdot-y)$ a.e. on $\R^N$.
	\end{lemma}
	
	\begin{proof}[Proof of Theorem~\ref{thm:main}]
		Lemma~\ref{lem:positivelevel} gives $0<c_\omega<\infty$,
		\textup{(i)} was proved in Section~\ref{sec:compactness}, and \textup{(iii)}
		is Lemma~\ref{lem:regularity}.
		
		\textup{(ii)} By Proposition~\ref{prop:VItoPDE}, every minimizer on
		$\M$ is a nonzero finite-energy weak solution of \eqref{eq:main}. On the other hand, by
		Lemma~\ref{lem:identities}, every nonzero finite-energy weak solution
		belongs to $\M$ and therefore has energy at least $c_\omega$. Since a
		minimizer on $\M$ exists by \textup{(i)}, $c_\omega$ is the least
		energy among the nonzero finite-energy weak solutions. Consequently,
		every minimizer on $\M$ is a ground state, and every ground state has
		energy $c_\omega$ and lies in $\M$, so it is a minimizer on $\M$.
		
		\textup{(iv)} Let $u$ be a ground state. By \textup{(ii)}, $u$ is a
		minimizer of $\I$ on $\M$. Set $v:=|u|$ and $w:=v^*$. Since $|\nabla v|=|\nabla u|$ a.e. on
		$\R^N$, we have $K(v)=K(u)$, $M(v)=M(u)$ and $L(v)=L(u)$. Hence
		$v\in\M$ and $\I(v)=\I(u)=c_\omega$, that is, $v$ is a minimizer of
		$\I$ on $\M$. By Lemma~\ref{lem:rearrangement}, $w$ is a nonnegative,
		radial and radially nonincreasing minimizer of $\I$ on $\M$, and
		\begin{equation}\label{eq:kinetic-equality}
			K(w)=K(v).
		\end{equation}
		By Proposition~\ref{prop:VItoPDE}, $w$
		is a finite-energy weak solution of \eqref{eq:main}. We write
		$w(x)=W(|x|)$. Then Lemma~\ref{lem:positive} gives
		$W\in \mathcal C^2([0,\infty))$ and
		\begin{equation}\label{eq:rearranged-strict}
			W(r)>0\quad(r\geq0),\qquad W'(r)<0\quad(r>0).
		\end{equation}
		
		We first show that
		\begin{equation}\label{eq:quadratic-equality}
			\norm{\nabla v}_2=\norm{\nabla w}_2.
		\end{equation}
		Since $v\in\K$ is bounded, it belongs to
		$W^{1,2j}(\R^N)$ for every integer $j\geq1$, and the
		P\'olya--Szeg\H{o} inequality gives
		$\norm{\nabla w}_{2j}\le\norm{\nabla v}_{2j}$.
		By \eqref{eq:Kseries} and \eqref{eq:kinetic-equality},
		\[
		\sum_{j\ge1}b_j\Bigl(\norm{\nabla v}_{2j}^{2j}-\norm{\nabla w}_{2j}^{2j}\Bigr)=K(v)-K(w)=0 .
		\]
		Since $b_j>0$ and every term of this series is nonnegative, each term
		vanishes. For $j=1$ this is
		\eqref{eq:quadratic-equality}.
		
		The set $C_w$ defined in \eqref{def:Cz*} is empty, because
		$|\nabla w(x)|=|W'(|x|)|>0$ for every $x\neq0$ by
		\eqref{eq:rearranged-strict}.
		We now apply Lemma~\ref{lem:BF} to $z=v$, whose Schwarz rearrangement
		is $z^*=w$. The hypothesis of the lemma is
		\eqref{eq:quadratic-equality}, and the right-hand side of
		\eqref{eq:BF} vanishes because $C_w=\emptyset$. Thus there exists
		$x_0\in\R^N$ such that
		\begin{equation}\label{eq:translate}
			v(x)=w(x-x_0)\qquad\text{for a.e. }x\in\R^N .
		\end{equation}
		Both sides of \eqref{eq:translate} are continuous, by
		Lemma~\ref{lem:bounded} and since $W\in \mathcal C^2([0,\infty))$. Hence the
		equality holds for every $x\in\R^N$, and
		\eqref{eq:rearranged-strict} gives
		\[
		|u(x)|=W(|x-x_0|)>0\qquad\text{for every }x\in\R^N .
		\]
		The function $u$ is continuous and has no zeros, so it has constant
		sign on the connected set $\R^N$. Therefore
		$u=\pm W(|\cdot-x_0|)$, and $W$ has the required properties by
		\eqref{eq:rearranged-strict}.
	\end{proof}
	
	We now prove a sharp inequality at a fixed frequency~$\omega$, whose
	optimal constant is expressed in terms of the ground-state energy
	$c_\omega$. It is the main step in the proof of Theorem~\ref{thm:sharp},
	and it also yields the upper bounds on $c_\omega$ in the proof of
	Theorem~\ref{thm:omega-limits}.
	
	\begin{proposition}[Sharp inequality at a fixed frequency]\label{prop:fixed-frequency}
		For every $\omega\in\R$ and every $u\in\K$,
		\begin{equation}\label{eq:sharp-explicit}
			L(u)-\omega M(u)
			\le N c_\omega^{-2/N}\left(\frac{2K(u)+M(u)}{N+2}\right)^{(N+2)/N}.
		\end{equation}
		For $u\ne0$, equality holds if and only if $u$ is a ground state of
		\eqref{eq:main} at the frequency $\omega$.
	\end{proposition}
	\begin{proof}
		Both sides of \eqref{eq:sharp-explicit} vanish for $u=0$. Let
		$u\ne0$. Then the right-hand side is positive, so we may assume that
		$L(u)-\omega M(u)>0$. In particular, $L(u)>-\infty$, that is,
		$u\in\D$. By \eqref{eq:energy}
		and \eqref{eq:scaling},
		\[
		\I(S_tu)=t^NK(u)+\frac{t^{N+2}}{2}\bigl(M(u)-(L(u)-\omega M(u))-2M(u)\log t\bigr)\qquad\text{for }t>0.
		\]
		Since $2\log t\ge1-t^{-2}$, with equality only at $t=1$, and $M(u)>0$, we get
		\begin{equation}\label{eq:sharp-chain}
			\begin{aligned}
				\I(S_tu)&\le\frac{t^N}{2}\bigl(2K(u)+M(u)\bigr)-\frac{t^{N+2}}{2}\bigl(L(u)-\omega M(u)\bigr)\\
				&\le\Bigl(\frac{N}{L(u)-\omega M(u)}\Bigr)^{\frac N2}\Bigl(\frac{2K(u)+M(u)}{N+2}\Bigr)^{\frac{N+2}{2}}
			\end{aligned}
		\end{equation}
		for every $t>0$. Here the first inequality is strict for $t\ne1$, and the last
		expression is the maximum over $t>0$ of the preceding one, attained at
		$t^2=N(2K(u)+M(u))/((N+2)(L(u)-\omega M(u)))$. By Lemma~\ref{lem:fiber}\textup{(i)},
		$S_{t_u}u\in\M$, so that $c_\omega\le\I(S_{t_u}u)$, and
		\eqref{eq:sharp-chain} with $t=t_u$ gives
		\begin{equation}\label{eq:level-upper}
			c_\omega\le\Bigl(\frac{N}{L(u)-\omega M(u)}\Bigr)^{\frac N2}\Bigl(\frac{2K(u)+M(u)}{N+2}\Bigr)^{\frac{N+2}{2}},
		\end{equation}
		which is equivalent to \eqref{eq:sharp-explicit}.
		
		If equality holds in \eqref{eq:sharp-explicit} for some $u\ne0$, then
		$u\in\D$, $L(u)-\omega M(u)>0$, $c_\omega=\I(S_{t_u}u)$ and the first inequality in
		\eqref{eq:sharp-chain} is an equality at $t=t_u$. Hence $t_u=1$, that
		is, $u\in\M$ and $\I(u)=c_\omega$, and $u$ is a ground state by
		Theorem~\ref{thm:main}\textup{(ii)}. Conversely, let $u$ be a ground
		state. Then $u\in\M$ and $\I(u)=c_\omega$ by
		Theorem~\ref{thm:main}\textup{(ii)}, and \eqref{eq:onM} gives
		\[
		2K(u)+M(u)=(N+2)c_\omega,\qquad L(u)-\omega M(u)=Nc_\omega,
		\]
		so equality holds in \eqref{eq:sharp-explicit}.
	\end{proof}
	
	\section{Asymptotics and the sharp logarithmic Sobolev inequality}\label{sec:omega-limits}
	
	As
	$\omega\to-\infty$ we use the amplitude rescaling $u=e^{\omega/2}v$, for
	which the kinetic energy becomes quadratic, and as $\omega\to+\infty$ we
	use the dilation $u=S_{e^{\omega/2}}v$, which preserves the gradient
	constraint and makes the kinetic energy negligible. Recall
	$V_{\pm\infty}$ and $A_N$ from \eqref{eq:Vpm}. We denote the coefficients
	in Theorem~\ref{thm:omega-limits} by
	\begin{equation}\label{eq:cgamma}
		\begin{aligned}
			c_{-\infty}&:=\frac12e^N\pi^{N/2},&\qquad
			\gamma_{-\infty}&:=\frac{N(N+2)}{2^{N/2+7}}e^{2N}\pi^{N/2},\\
			c_{+\infty}&:=\frac{2|B_1|A_N^{N+2}}{(N+1)(N+2)^2},&\qquad
			\gamma_{+\infty}&:=|B_1|A_N^N .
		\end{aligned}
	\end{equation}
	Throughout this section, $M(v)=\norm v_2^2$
	for $v\in L^2(\R^N)$, and
	$L(v)=\int_{\R^N}v^2\log v^2\dx\in[-\infty,\infty)$ for every
	$v\in H^1(\R^N)$. The positive part of $v^2\log v^2$ is integrable by
	the Sobolev embedding.
	
	The two limit problems are governed by known sharp inequalities.
	The first one is the Euclidean logarithmic Sobolev inequality
	\cite{Gr,We} recalled before Theorem~\ref{thm:sharp}. Applied to
	$u/\norm u_2$, it gives
	\begin{equation}\label{eq:LSI}
		L(u)\le M(u)\log M(u)+\frac N2\,M(u)\log\frac{2\norm{\nabla u}_2^2}{\pi eN\,M(u)}
		\qquad\text{for }u\in H^1(\R^N)\setminus\{0\}.
	\end{equation}
	By \cite{Ca}, equality holds in \eqref{eq:LSI} if and only if
	$u(x)=a\,e^{-b|x-x_0|^2}$ for some $a\ne0$, $b>0$ and $x_0\in\R^N$. The second one is the
	sharp logarithmic inequality for Lipschitz functions from
	\cite[Theorem~1.1 and Corollary~3.1]{LMZLip}. Every globally Lipschitz
	function $v\in L^2(\R^N)\setminus\{0\}$ satisfies
	\begin{equation}\label{eq:lip-log-LMZ}
		\frac{1}{M(v)}\int_{\R^N}v^2\log\frac{v^2}{M(v)}\dx
		\le\frac{N}{N+2}\log\frac{\norm{\nabla v}_\infty^2}{M(v)}
		+2\log H_N-2\sum_{k=3}^{N+2}\frac1k ,
	\end{equation}
	where $H_N$ is given by \eqref{eq:cone-data} and the integral on
	the left-hand side takes values in $[-\infty,\infty)$. Equality holds
	if and only if
	$v=\pm(a-b|\cdot-x_0|)_+$ for some $a,b>0$ and $x_0\in\R^N$. Every
	$v\in\K\setminus\{0\}$ is globally Lipschitz by Lemma~\ref{lem:bounded}
	and satisfies $0<\norm{\nabla v}_\infty\le1$, and for such $v$ the
	left-hand side of \eqref{eq:lip-log-LMZ} equals $L(v)/M(v)-\log M(v)$.
	Since $M(V_{+\infty})=(A_N/H_N)^{N+2}$ and
	$2\log A_N-2\sum_{k=3}^{N+2}\frac1k=\frac{N}{N+2}$ by \eqref{eq:Vpm}, the
	inequality \eqref{eq:lip-log-LMZ} gives
	\begin{equation}\label{eq:lip-log}
		\frac{L(v)}{M(v)}\le\frac{N}{N+2}+\frac{2}{N+2}\log\frac{M(v)}{M(V_{+\infty})}
		\qquad\text{for }v\in\K\setminus\{0\},
	\end{equation}
	in which equality holds if and only if $v=\pm(a-|\cdot-x_0|)_+$ for some
	$a>0$ and $x_0\in\R^N$. A direct computation gives
	\begin{equation}\label{eq:V-values}
		\begin{aligned}
			&M(V_{-\infty})=2c_{-\infty},\qquad
			\norm{\nabla V_{-\infty}}_2^2=L(V_{-\infty})=Nc_{-\infty},\qquad
			\norm{\nabla V_{-\infty}}_4^4=8\gamma_{-\infty},\\
			&M(V_{+\infty})=(N+2)c_{+\infty},\qquad
			L(V_{+\infty})=Nc_{+\infty},\qquad
			K(V_{+\infty})=\gamma_{+\infty}.
		\end{aligned}
	\end{equation}
	For $L(V_{-\infty})$ we used $\log V_{-\infty}^2=N-|x|^2$ and
	$|\nabla V_{-\infty}|=|x|V_{-\infty}$, and for $L(V_{+\infty})$ the case of
	equality in \eqref{eq:lip-log}.
	
	\begin{lemma}\label{lem:limit-inequalities}
		The following statements hold:
		\begin{enumerate}
			\item For every $v\in H^1(\R^N)$,
			\begin{equation}\label{eq:limit-minus}
				\int_{\R^N}v^2\log v^2\dx\le
				\frac{N}{(N+2)^{\frac{N+2}{N}}c_{-\infty}^{\frac2N}}
				\left(\int_{\R^N}\bigl(|\nabla v|^2+v^2\bigr)\dx\right)^{\frac{N+2}{N}},
			\end{equation}
			and equality holds for $v\ne0$ if and only if
			$v=\pm V_{-\infty}(\cdot-x_0)$ for some $x_0\in\R^N$.
			\item For every $v\in\K$,
			\begin{equation}\label{eq:limit-plus}
				\int_{\R^N}v^2\log v^2\dx\le
				\frac{N}{(N+2)^{\frac{N+2}{N}}c_{+\infty}^{\frac2N}}
				\left(\int_{\R^N}v^2\dx\right)^{\frac{N+2}{N}},
			\end{equation}
			and equality holds for $v\ne0$ if and only if
			$v=\pm V_{+\infty}(\cdot-x_0)$ for some $x_0\in\R^N$.
		\end{enumerate}
	\end{lemma}
	\begin{proof}
		Both inequalities are trivial for $v=0$, so let $v\ne0$.
		
		\textup{(i)} We write the right-hand side of \eqref{eq:LSI} as a
		single logarithm, and then we apply the inequality $\log s\le s/e$ for
		$s>0$ and Young's inequality
		$p^{\frac{N}{N+2}}q^{\frac{2}{N+2}}\le\frac{Np+2q}{N+2}$ with
		$p=\norm{\nabla v}_2^2/N$ and $q=M(v)/2$. This gives
		\begin{equation}\label{eq:limit-chain}
			\begin{aligned}
				L(v)&\le\frac N2\,M(v)\log\frac{2\norm{\nabla v}_2^2}{\pi eN\,M(v)^{\frac{N-2}{N}}}
				\le\frac{1}{\pi e^2}\,\norm{\nabla v}_2^2\,M(v)^{\frac2N}\\
				&\le\frac{N\,2^{\frac2N}}{\pi e^2}
				\Bigl(\frac{\norm{\nabla v}_2^2+M(v)}{N+2}\Bigr)^{\frac{N+2}{N}},
			\end{aligned}
		\end{equation}
		which is \eqref{eq:limit-minus}, because
		$c_{-\infty}^{2/N}=2^{-2/N}\pi e^2$. The first inequality in
		\eqref{eq:limit-chain} is an equality if and only if
		$v(x)=a\,e^{-b|x-x_0|^2}$, the second one if and only if
		$2\norm{\nabla v}_2^2=\pi e^2N\,M(v)^{(N-2)/N}$, and the third one if and
		only if $2\norm{\nabla v}_2^2=N\,M(v)$. For $v(x)=a\,e^{-b|x-x_0|^2}$ we
		have $M(v)=a^2(\pi/(2b))^{N/2}$ and $\norm{\nabla v}_2^2=Nb\,M(v)$, so the
		last two conditions hold if and only if $b=\frac12$ and $a^2=e^N$. Hence
		equality holds in \eqref{eq:limit-minus} if and only if
		$v=\pm V_{-\infty}(\cdot-x_0)$.
		
		\textup{(ii)} By \eqref{eq:V-values},
		\eqref{eq:lip-log} and $1+\log s\le s$,
		\[
		L(v)\le\frac{N}{N+2}\,M(v)\biggl(1+\log\Bigl(\frac{M(v)}{(N+2)c_{+\infty}}\Bigr)^{\frac2N}\biggr)
		\le\frac{N}{N+2}\,M(v)\Bigl(\frac{M(v)}{(N+2)c_{+\infty}}\Bigr)^{\frac2N},
		\]
		which is \eqref{eq:limit-plus}. Equality holds if and only if
		$M(v)=(N+2)c_{+\infty}$ and
		$v=\pm(a-|\cdot-x_0|)_+$. Since
		$M((a-|\cdot|)_+)=2|B_1|a^{N+2}/((N+1)(N+2))$, this means that $a=A_N$,
		that is, $v=\pm V_{+\infty}(\cdot-x_0)$.
	\end{proof}
	
	\begin{lemma}\label{lem:usc}
		Let $(v_n)\subset H^1(\R^N)$ be a sequence of nonnegative, radial and
		radially nonincreasing functions such that $v_n\rightharpoonup v$ in
		$H^1(\R^N)$ as $n\to\infty$. Then $\limsup_{n\to\infty}L(v_n)\le L(v)$.
	\end{lemma}
	\begin{proof}
		Passing to a subsequence, we may assume that
		$L(v_n)\to\limsup_{n\to\infty}L(v_n)$ and that $v_n\to v$ a.e. on $\R^N$
		as $n\to\infty$. Since $(v_n)$ is bounded in $L^2(\R^N)$ and $v_n$ is
		radially nonincreasing, there is $R>0$ such that
		\[
		|B_1|\,|x|^Nv_n(x)^2\le\int_{B_{|x|}(0)}v_n^2\,dy\le|B_1|R^N
		\qquad\text{for }x\ne0\text{ and }n\ge1.
		\]
		Hence $0\le v_n\le1$ on $\R^N\setminus B_R(0)$ for every $n$, and also $0\le v\le1$ a.e. on
		$\R^N\setminus B_R(0)$. Thus $(v_n^2\log v_n^2)_+$ and
		$(v^2\log v^2)_+$ vanish a.e. on $\R^N\setminus B_R(0)$. Since
		$(s^2\log s^2)_+\le C|s|^p$ for some $p\in(2,2^*)$ and $C>0$, and $v_n\to v$ in
		$L^p(B_R(0))$ by the Rellich--Kondrachov theorem, we get
		$\int_{\R^N}(v_n^2\log v_n^2)_+\dx\to\int_{\R^N}(v^2\log v^2)_+\dx$
		as $n\to\infty$. On the other hand, with $s_-:=\max\{-s,0\}$,
		Fatou's lemma gives
		$\int_{\R^N}(v^2\log v^2)_-\dx
		\le\liminf_{n\to\infty}\int_{\R^N}(v_n^2\log v_n^2)_-\dx$.
		Therefore,
		\[
		\lim_{n\to\infty}L(v_n)=\int_{\R^N}(v^2\log v^2)_+\dx
		-\liminf_{n\to\infty}\int_{\R^N}(v_n^2\log v_n^2)_-\dx
		\le L(v),
		\]
		which completes the proof.
	\end{proof}
	
	\begin{proof}[Proof of Theorem~\ref{thm:omega-limits}\textup{(i)}]
		Let
		\begin{equation}\label{eq:v-minus}
			v_\omega:=e^{-\omega/2}u_\omega\qquad\text{and}\qquad
			d_\omega:=e^{-\omega}c_\omega .
		\end{equation}
		For every $v\in H^1(\R^N)$ with
		$e^{\omega/2}v\in\K$ we have
		\begin{equation}\label{eq:amp-scaling}
			M(e^{\omega/2}v)=e^{\omega}M(v),\qquad
			L(e^{\omega/2}v)-\omega M(e^{\omega/2}v)=e^{\omega}L(v).
		\end{equation}
		Moreover, the expansion \eqref{eq:Kseries}, in which $b_1=\frac12$,
		$b_2=\frac18$ and $\sum_{j\ge3}b_j=\frac38$, gives
		\begin{equation}\label{eq:K-expansion}
			\frac{e^{\omega}}{4}\norm{\nabla v}_4^4
			\le2e^{-\omega}K(e^{\omega/2}v)-\norm{\nabla v}_2^2
			\le\frac{e^{\omega}}{4}\norm{\nabla v}_4^4+e^{2\omega}\norm{\nabla v}_6^6 .
		\end{equation}
		In the upper bound we used that
		$e^{j\omega}|\nabla v|^{2j}\le e^{3\omega}|\nabla v|^6$ for $j\ge3$,
		which holds because $e^{\omega/2}|\nabla v|\le1$. By
		Theorem~\ref{thm:main}\textup{(ii)}, we have $u_\omega\in\M$ and
		$\I(u_\omega)=c_\omega$. Hence \eqref{eq:onM}, \eqref{eq:amp-scaling}
		and the lower bound in \eqref{eq:K-expansion} give
		\begin{equation}\label{eq:gs-minus}
			L(v_\omega)=Nd_\omega\qquad\text{and}\qquad
			\norm{v_\omega}_X^2+\frac{e^{\omega}}{4}\norm{\nabla v_\omega}_4^4
			\le(N+2)d_\omega .
		\end{equation}
		
		We first bound $d_\omega$ from below. By
		Lemma~\ref{lem:limit-inequalities}\textup{(i)} and \eqref{eq:gs-minus},
		\[
		Nd_\omega\le\frac{N}{(N+2)^{\frac{N+2}{N}}c_{-\infty}^{\frac2N}}
		\Bigl((N+2)d_\omega-\frac{e^{\omega}}{4}\norm{\nabla v_\omega}_4^4\Bigr)^{\frac{N+2}{N}},
		\]
		that is,
		\[
		c_{-\infty}\le d_\omega\Bigl(1-\frac{e^{\omega}\norm{\nabla v_\omega}_4^4}{4(N+2)d_\omega}\Bigr)^{\frac{N+2}{2}} .
		\]
		Since
		\begin{equation}\label{eq:elem}
			(1-s)^{\frac{N+2}{2}}\le e^{-\frac{N+2}{2}s}\le\Bigl(1+\frac{N+2}{2}\,s\Bigr)^{-1}
			\qquad\text{for }s\in[0,1],
		\end{equation}
		we get
		\begin{equation}\label{eq:lower-minus}
			d_\omega\ge c_{-\infty}+\frac{c_{-\infty}e^{\omega}}{8d_\omega}\norm{\nabla v_\omega}_4^4
			\qquad\text{for every }\omega\in\R.
		\end{equation}
		Next we bound $d_\omega$ from above. Let $\omega\le1-N$. Since
		$|\nabla V_{-\infty}(x)|=|x|e^{(N-|x|^2)/2}\le e^{(N-1)/2}$, the function
		$z:=e^{\omega/2}V_{-\infty}$ belongs to $\D$. By \eqref{eq:amp-scaling},
		\eqref{eq:K-expansion} and \eqref{eq:V-values},
		\[
		L(z)-\omega M(z)=Nc_{-\infty}e^{\omega},\qquad
		2K(z)+M(z)\le e^{\omega}\bigl((N+2)c_{-\infty}+2\gamma_{-\infty}e^{\omega}
		+e^{2\omega}\norm{\nabla V_{-\infty}}_6^6\bigr).
		\]
		Hence Proposition~\ref{prop:fixed-frequency}, in the form \eqref{eq:level-upper} with $u=z$, gives
		\begin{equation}\label{eq:upper-minus}
			\begin{aligned}
				d_\omega&\le c_{-\infty}\Bigl(1+\frac{2\gamma_{-\infty}e^{\omega}
					+e^{2\omega}\norm{\nabla V_{-\infty}}_6^6}{(N+2)c_{-\infty}}\Bigr)^{\frac{N+2}{2}}\\
				&=c_{-\infty}+\gamma_{-\infty}e^{\omega}+O(e^{2\omega})
				\qquad\text{as }\omega\to-\infty .
			\end{aligned}
		\end{equation}
		By \eqref{eq:lower-minus} and \eqref{eq:upper-minus},
		$d_\omega\to c_{-\infty}$ as $\omega\to-\infty$, and then $(v_\omega)_{\omega\le1-N}$ is
		bounded in $H^1(\R^N)$ by \eqref{eq:gs-minus}. To prove that $v_\omega$
		converges, let $\omega_n\to-\infty$. Up to a subsequence,
		$v_{\omega_n}\rightharpoonup v$ in $H^1(\R^N)$ as $n\to\infty$, where $v$ is nonnegative
		and radial. By Theorem~\ref{thm:main}\textup{(iv)}, the functions
		$v_{\omega_n}$ are radially decreasing, so Lemma~\ref{lem:usc} and
		\eqref{eq:gs-minus} give
		\[
		L(v)\ge\lim_{n\to\infty}L(v_{\omega_n})=Nc_{-\infty},\qquad
		\norm v_X^2\le\liminf_{n\to\infty}\norm{v_{\omega_n}}_X^2
		\le\limsup_{n\to\infty}\norm{v_{\omega_n}}_X^2\le(N+2)c_{-\infty}.
		\]
		Thus $v\ne0$ and, by \eqref{eq:limit-minus},
		\[
		Nc_{-\infty}\le L(v)\le\frac{N}{(N+2)^{\frac{N+2}{N}}c_{-\infty}^{\frac2N}}
		\bigl(\norm v_X^2\bigr)^{\frac{N+2}{N}}\le Nc_{-\infty} .
		\]
		Hence equality holds in \eqref{eq:limit-minus}, so that
		$v=V_{-\infty}$, because $v$ is nonnegative and radial. Moreover,
		$\norm{v_{\omega_n}}_X\to\norm v_X$ as $n\to\infty$, and therefore
		$v_{\omega_n}\to V_{-\infty}$ in $H^1(\R^N)$. Since the sequence
		$(\omega_n)$ was arbitrary, $v_\omega\to V_{-\infty}$ in $H^1(\R^N)$ as
		$\omega\to-\infty$.
		
		It remains to find the second term of the expansion. By
		\eqref{eq:lower-minus},
		\[
		e^{-\omega}(d_\omega-c_{-\infty})
		\ge\frac{c_{-\infty}}{8d_\omega}\norm{\nabla v_\omega}_4^4
		\qquad\text{for every }\omega\in\R.
		\]
		Let $\omega_n\to-\infty$ be such that
		$\norm{\nabla v_{\omega_n}}_4^4\to
		\liminf_{\omega\to-\infty}\norm{\nabla v_\omega}_4^4$ as $n\to\infty$. Since
		$\nabla v_{\omega_n}\to\nabla V_{-\infty}$ in $L^2(\R^N)$, a subsequence
		converges a.e. on $\R^N$, and Fatou's lemma and \eqref{eq:V-values} give
		\[
		\liminf_{\omega\to-\infty}\norm{\nabla v_\omega}_4^4
		\ge\norm{\nabla V_{-\infty}}_4^4=8\gamma_{-\infty} .
		\]
		Since $d_\omega\to c_{-\infty}$ as $\omega\to-\infty$, we conclude that
		\[
		\liminf_{\omega\to-\infty}e^{-\omega}(d_\omega-c_{-\infty})\ge\gamma_{-\infty} .
		\]
		Together with \eqref{eq:upper-minus} this yields
		\[
		d_\omega=c_{-\infty}+\gamma_{-\infty}e^{\omega}+o(e^{\omega})
		\qquad\text{as }\omega\to-\infty ,
		\]
		which, by \eqref{eq:v-minus} and \eqref{eq:cgamma}, is the expansion in \textup{(i)}.
	\end{proof}
	
	\begin{proof}[Proof of Theorem~\ref{thm:omega-limits}\textup{(ii)}]
		Let $t:=e^{\omega/2}$ and
		\begin{equation}\label{eq:v-plus}
			v_\omega:=e^{-\omega/2}u_\omega(e^{\omega/2}\,\cdot\,)\qquad\text{and}\qquad
			d_\omega:=e^{-(N+2)\omega/2}c_\omega ,
		\end{equation}
		so that $u_\omega=S_tv_\omega$ and
		$v_\omega\in\D$. By \eqref{eq:scaling}, for every $v\in\D$,
		\begin{equation}\label{eq:dil-scaling}
			L(S_tv)-\omega M(S_tv)=t^{N+2}L(v),\qquad
			2K(S_tv)+M(S_tv)=t^{N+2}\bigl(M(v)+2e^{-\omega}K(v)\bigr).
		\end{equation}
		By Theorem~\ref{thm:main}\textup{(ii)}, we have $u_\omega\in\M$ and
		$\I(u_\omega)=c_\omega$. Hence \eqref{eq:onM} and \eqref{eq:dil-scaling}
		give
		\begin{equation}\label{eq:gs-plus}
			L(v_\omega)=Nd_\omega\qquad\text{and}\qquad
			M(v_\omega)+2e^{-\omega}K(v_\omega)=(N+2)d_\omega .
		\end{equation}
		We first bound $d_\omega$ from below. Since
		$v_\omega\in\K$, Lemma~\ref{lem:limit-inequalities}\textup{(ii)} and
		\eqref{eq:gs-plus} give
		\[
		Nd_\omega\le\frac{N}{(N+2)^{\frac{N+2}{N}}c_{+\infty}^{\frac2N}}
		\bigl((N+2)d_\omega-2e^{-\omega}K(v_\omega)\bigr)^{\frac{N+2}{N}},
		\]
		that is,
		\[
		c_{+\infty}\le d_\omega\Bigl(1-\frac{2e^{-\omega}K(v_\omega)}{(N+2)d_\omega}\Bigr)^{\frac{N+2}{2}} .
		\]
		Hence \eqref{eq:elem} gives
		\begin{equation}\label{eq:lower-plus}
			d_\omega\ge c_{+\infty}+\frac{c_{+\infty}e^{-\omega}}{d_\omega}\,K(v_\omega)
			\qquad\text{for every }\omega\in\R.
		\end{equation}
		For the bound from above we use the function $z:=S_tV_{+\infty}$, which
		belongs to $\D$. By
		\eqref{eq:dil-scaling} and \eqref{eq:V-values},
		\[
		L(z)-\omega M(z)=Nc_{+\infty}t^{N+2},\qquad
		2K(z)+M(z)=t^{N+2}\bigl((N+2)c_{+\infty}+2\gamma_{+\infty}e^{-\omega}\bigr).
		\]
		Hence Proposition~\ref{prop:fixed-frequency}, in the form \eqref{eq:level-upper} with $u=z$, gives
		\begin{equation}\label{eq:upper-plus}
			d_\omega\le c_{+\infty}\Bigl(1+\frac{2\gamma_{+\infty}e^{-\omega}}{(N+2)c_{+\infty}}\Bigr)^{\frac{N+2}{2}}
			=c_{+\infty}+\gamma_{+\infty}e^{-\omega}+O(e^{-2\omega})
			\qquad\text{as }\omega\to+\infty .
		\end{equation}
		By \eqref{eq:lower-plus} and \eqref{eq:upper-plus},
		$d_\omega\to c_{+\infty}$ as $\omega\to+\infty$ and
		\begin{equation}\label{eq:K-limsup}
			\limsup_{\omega\to+\infty}K(v_\omega)\le\gamma_{+\infty}=K(V_{+\infty}).
		\end{equation}
		In particular, by \eqref{eq:gs-plus} and \eqref{eq:kineticbounds},
		there is $\omega_0\in\R$ such that $(v_\omega)_{\omega\ge\omega_0}$ is bounded in $X$, and $M(v_\omega)\to(N+2)c_{+\infty}$ as
		$\omega\to+\infty$.
		
		We now identify the limit of $v_\omega$. Let $\omega_n\to+\infty$. Up to
		a subsequence, $v_{\omega_n}\rightharpoonup v$ in $X$ as $n\to\infty$, where $v\in\K$ is
		nonnegative and radial. By Lemma~\ref{lem:usc} and \eqref{eq:gs-plus},
		\[
		L(v)\ge\lim_{n\to\infty}L(v_{\omega_n})=Nc_{+\infty},\qquad
		M(v)\le\lim_{n\to\infty}M(v_{\omega_n})=(N+2)c_{+\infty}.
		\]
		Thus $v\ne0$ and, by \eqref{eq:limit-plus},
		\[
		Nc_{+\infty}\le L(v)\le\frac{N}{(N+2)^{\frac{N+2}{N}}c_{+\infty}^{\frac2N}}
		M(v)^{\frac{N+2}{N}}\le Nc_{+\infty} .
		\]
		Hence equality holds in \eqref{eq:limit-plus}, so that $v=V_{+\infty}$,
		because $v$ is nonnegative and radial, and
		$M(v_{\omega_n})\to M(V_{+\infty})$ as $n\to\infty$. Since $K$ is weakly
		lower semicontinuous, \eqref{eq:K-limsup} gives
		$K(v_{\omega_n})\to K(V_{+\infty})$, and Lemma~\ref{lem:strong} shows that
		$v_{\omega_n}\to V_{+\infty}$ in $X$. Since the sequence $(\omega_n)$ was
		arbitrary,
		\begin{equation}\label{eq:plus-conv}
			v_\omega\to V_{+\infty}\ \text{ in }X\qquad\text{and}\qquad
			K(v_\omega)\to\gamma_{+\infty}\qquad\text{as }\omega\to+\infty .
		\end{equation}
		The convergence also holds in $L^\infty(\R^N)$. Indeed, the function
		$\frac12(v_\omega-V_{+\infty})$ belongs to $\K$, because $\K$ is convex
		and symmetric. Hence the second inequality in \eqref{eq:Linfty} and
		\eqref{eq:plus-conv} give
		\[
		\norm{v_\omega-V_{+\infty}}_\infty^{N+2}
		\le\frac{4^{N+1}}{|B_1|}\,\norm{v_\omega-V_{+\infty}}_2^2\to0
		\qquad\text{as }\omega\to+\infty .
		\]
		
		Finally, \eqref{eq:lower-plus} and \eqref{eq:plus-conv} give
		\[
		\liminf_{\omega\to+\infty}e^{\omega}(d_\omega-c_{+\infty})
		\ge\lim_{\omega\to+\infty}\frac{c_{+\infty}}{d_\omega}\,K(v_\omega)
		=\gamma_{+\infty}.
		\]
		Together with \eqref{eq:upper-plus} this yields
		\[
		d_\omega=c_{+\infty}+\gamma_{+\infty}e^{-\omega}+o(e^{-\omega})
		\qquad\text{as }\omega\to+\infty ,
		\]
		which, by \eqref{eq:v-plus} and \eqref{eq:cgamma}, is the expansion in \textup{(ii)}.
	\end{proof}
	
	\begin{remark}\label{rem:limits}
		\leavevmode
		\begin{enumerate}
			\item By \eqref{eq:lower-minus} and \eqref{eq:lower-plus},
			$c_\omega\ge\max\bigl\{c_{-\infty}e^{\omega},\,c_{+\infty}e^{(N+2)\omega/2}\bigr\}$
			for every $\omega\in\R$.
			
			\item The inequalities \eqref{eq:limit-minus} and
			\eqref{eq:limit-plus} are the limits of \eqref{eq:sharp-explicit} as
			$\omega\to-\infty$ and as $\omega\to+\infty$.
			Indeed, if $v\in H^1(\R^N)$ has a bounded gradient, then
			taking $u=e^{\omega/2}v$ in \eqref{eq:sharp-explicit}, dividing
			by~$e^{\omega}$ and letting $\omega\to-\infty$ gives
			\eqref{eq:limit-minus}, by \eqref{eq:amp-scaling},
			\eqref{eq:K-expansion} and Theorem~\ref{thm:omega-limits}\textup{(i)}.
			\par
			The restriction that $\nabla v$ be bounded can be removed
			by approximation. Indeed, for every $R>0$, the functional $L$ is
			continuous on $H_0^1(B_R)$ since
			$|s^2\log s^2|\le C_p(1+|s|^p)$ for $2<p<2^*$.
			Hence \eqref{eq:limit-minus} holds for every compactly supported
			$v\in H^1(\R^N)$ by density.
			For a general $v\in H^1(\R^N)$, we may assume that $L(v)>-\infty$.
			Let $\chi_R(x)=\chi(x/R)$, where $\chi\in\mathcal C_c^\infty(\R^N)$,
			$0\le\chi\le1$ and $\chi=1$ on $B_1$.
			Then $\chi_Rv\to v$ in $H^1(\R^N)$ and, since
			\[
			|(\chi_Rv)^2\log((\chi_Rv)^2)|
			\le |v^2\log v^2|+v^2/e,
			\]
			we have $L(\chi_Rv)\to L(v)$ by dominated convergence.
			Applying \eqref{eq:limit-minus} to $\chi_Rv$ and letting
			$R\to\infty$ yields the conclusion.
			\par
			Now let $v\in\K$. If $L(v)=-\infty$, then \eqref{eq:limit-plus}
			is trivial. Otherwise, $v\in\D$. Taking $u=S_{e^{\omega/2}}v$ in
			\eqref{eq:sharp-explicit}, dividing by~$e^{(N+2)\omega/2}$ and letting
			$\omega\to+\infty$, we obtain \eqref{eq:limit-plus} by
			\eqref{eq:dil-scaling} and Theorem~\ref{thm:omega-limits}\textup{(ii)}.
			
			\item The bound $\norm{\nabla u}_\infty<1$ in
			Theorem~\ref{thm:main}\textup{(iii)} is not uniform with respect to
			$\omega$. Indeed, let $u_\omega$ be as in
			Theorem~\ref{thm:omega-limits} and let $v_\omega$ be given by
			\eqref{eq:v-plus}. Then
			$\norm{\nabla u_\omega}_\infty=\norm{\nabla v_\omega}_\infty$, and
			$v_\omega\to V_{+\infty}$ in $L^\infty(\R^N)$ as $\omega\to+\infty$. If
			there were $\theta<1$ and a sequence $\omega_n\to+\infty$ such that
			$\norm{\nabla v_{\omega_n}}_\infty\le\theta$ for every $n$, then
			$V_{+\infty}$ would be $\theta$-Lipschitz. This is impossible, because
			$|\nabla V_{+\infty}|=1$ on $B_{A_N}(0)\setminus\{0\}$. Therefore,
			\[
			\norm{\nabla u_\omega}_\infty\to1\qquad\text{as }\omega\to+\infty .
			\]
		\end{enumerate}
	\end{remark}
	
	We now use Proposition~\ref{prop:fixed-frequency} and
	Theorem~\ref{thm:omega-limits} to eliminate $\omega$ from
	\eqref{eq:sharp-explicit}. Recall that $s(u)=L(u)/M(u)$ for
	$u\in\D\setminus\{0\}$, and set
	\[
	Q(u):=\frac{2K(u)+M(u)}{N+2}\qquad\text{for }u\in\K .
	\]
	
	\begin{proof}[Proof of Theorem~\ref{thm:sharp}]
		We first show that the maximum defining $\CN$ is attained. By
		Proposition~\ref{prop:fixed-frequency} and since ground states exist by
		Theorem~\ref{thm:main},
		\begin{equation}\label{eq:frequency-formula}
			N c_\omega^{-2/N}=
			\max_{u\in\D\setminus\{0\}}\frac{L(u)-\omega M(u)}{Q(u)^{(N+2)/N}}
			\qquad\text{for every }\omega\in\R.
		\end{equation}
		For every fixed $u$, the quotient on the right-hand side is an affine
		function of $\omega$. Hence $\omega\mapsto Nc_\omega^{-2/N}$ is a finite
		convex function on $\R$, and therefore it is continuous. Consequently,
		$\omega\mapsto c_\omega$ is continuous as well. By
		Theorem~\ref{thm:omega-limits}, the quotient
		$e^{N(\omega+1)/2}/c_\omega$ is of order $e^{(N-2)\omega/2}$ as
		$\omega\to-\infty$ and of order $e^{-\omega}$ as $\omega\to+\infty$.
		Since $N\ge3$, it tends to zero in both cases, and so it attains a
		positive maximum on $\R$, which is $\CN$.
		
		Next we optimize over $\omega$. Let $z\in\D\setminus\{0\}$. By
		\eqref{eq:frequency-formula} and the definition of $\CN$, for every
		$\omega\in\R$,
		\begin{equation}\label{eq:frequency-chain}
			e^{\omega+1}\bigl(L(z)-\omega M(z)\bigr)
			\le N e^{\omega+1}c_\omega^{-2/N}Q(z)^{(N+2)/N}
			\le N\CN^{2/N}Q(z)^{(N+2)/N}.
		\end{equation}
		As a function of $\omega$, the left-hand side attains its maximum only
		at $\omega=s(z)-1$. Thus, we have
		\begin{equation}\label{eq:frequency-max}
			M(z)e^{s(z)}\le N\CN^{2/N}Q(z)^{(N+2)/N}.
		\end{equation}
		Moreover, equality holds in \eqref{eq:frequency-max} if and only if
		both inequalities in \eqref{eq:frequency-chain} are equalities for
		$\omega=s(z)-1$. By Proposition~\ref{prop:fixed-frequency}, this is the
		case if and only if $z$ is a ground state at the frequency $s(z)-1$ and
		this frequency maximizes $e^{N(\omega+1)/2}/c_\omega$.
		
		Now let $\omega_*$ be a frequency at which the maximum defining $\CN$ is
		attained, and let $w$ be a ground state at the frequency $\omega_*$.
		Then both inequalities in \eqref{eq:frequency-chain} are equalities for
		$z=w$ and $\omega=\omega_*$. Since the last expression in
		\eqref{eq:frequency-chain} does not depend on $\omega$, the left-hand
		side with $z=w$ attains its maximum at $\omega=\omega_*$. Hence
		$\omega_*=s(w)-1$, that is, $L(w)-\omega_*M(w)=M(w)$, and
		\eqref{eq:onM} gives
		\[
		M(w)=Nc_{\omega_*},\qquad
		2K(w)+M(w)=(N+2)c_{\omega_*}.
		\]
		Therefore,
		\[
		K(w)=c_{\omega_*}\qquad\text{and}\qquad
		\frac{e^{Ns(w)/2}}{K(w)}=\frac{e^{N(\omega_*+1)/2}}{c_{\omega_*}}=\CN .
		\]
		
		We now prove \eqref{eq:sharp}. Let $u\in\K$ with $M(u)=1$. If
		$u\notin\D$, then $L(u)=-\infty$ and \eqref{eq:sharp} holds with strict
		inequality. Let $u\in\D$, and set $\tau:=\sqrt{NK(u)}$ and
		$v:=S_\tau u$. By \eqref{eq:scaling},
		\[
		M(v)=NK(v),\qquad Q(v)=K(v),\qquad
		\frac{e^{Ns(v)/2}}{K(v)}=\frac{e^{NL(u)/2}}{K(u)}.
		\]
		Hence \eqref{eq:frequency-max} with $z=v$ gives
		$e^{s(v)}\le(\CN K(v))^{2/N}$, that is, $e^{NL(u)/2}\le\CN K(u)$, which
		is \eqref{eq:sharp}.
		
		It remains to characterize the case of equality. If equality holds in
		\eqref{eq:sharp}, then it holds in \eqref{eq:frequency-max} for $z=v$,
		so that $v$ is a ground state at a frequency $\omega_*$ which maximizes
		$e^{N(\omega+1)/2}/c_\omega$. By the previous step,
		$M(v)=Nc_{\omega_*}$.
		Since $M(v)=\tau^{N+2}$, we obtain $u=S_{1/\tau}v=S_{t_*}v$ with
		$t_*=(Nc_{\omega_*})^{-1/(N+2)}$. Conversely, let $\omega_*$ and $w$ be
		as above. Then $M(S_{t_*}w)=t_*^{N+2}M(w)=1$ and, since the quotient
		$e^{Ns(u)/2}/K(u)$ is invariant under the dilations by
		\eqref{eq:scaling},
		\[
		\frac{e^{NL(S_{t_*}w)/2}}{K(S_{t_*}w)}=\frac{e^{Ns(w)/2}}{K(w)}=\CN .
		\]
		Thus $S_{t_*}w$ attains equality in \eqref{eq:sharp}. In particular, the
		constant $\CN$ is optimal.
	\end{proof}
	
	\begin{proof}[Proof of Theorem~\ref{thm:bounds}]
		For the lower bound, recall that $Z(x)=(H_N-|x|)_+$ satisfies
		$M(Z)=1$ and $\norm{\nabla Z}_\infty=1$. Since $Z$ attains equality
		in \eqref{eq:lip-log-LMZ}, we have $s(Z)=2\log H_N-2h_N$.
		For $0<b\le1$,
		\[
		s(bZ)=s(Z)+2\log b,\qquad
		K(bZ)=|B_1|H_N^N\bigl(1-\sqrt{1-b^2}\bigr).
		\]
		Since $bZ$ has compact support, it cannot be a dilation of a ground
		state by Theorem~\ref{thm:main}\textup{(iv)}. Thus \eqref{eq:sharp-mass}
		gives the strict inequality
		\[
		\CN>\frac{e^{Ns(bZ)/2}}{K(bZ)}=\Lambda_N f(b),
		\qquad f(b):=\frac{b^N}{1-\sqrt{1-b^2}}.
		\]
		For $0<b<1$ we have $bf'(b)/f(b)=N-1-(1-b^2)^{-1/2}$.
		Hence $f$ attains its maximum at $b_*=\sqrt{1-(N-1)^{-2}}$, where
		$f(b_*)=\frac{N}{N-1}b_*^{N-2}$. This proves the lower bound in
		\eqref{eq:CN-bounds}.
		
		For the upper bound, let $u$ be an extremal of \eqref{eq:sharp}, which
		exists by Theorem~\ref{thm:sharp}. Since $M(u)=1$ and
		$\norm{\nabla u}_\infty\le1$, \eqref{eq:lip-log-LMZ} gives
		\[
		L(u)\le2\log H_N-2h_N=2\log\bigl(H_Ne^{-h_N}\bigr).
		\]
		On the other hand, $1-\sqrt{1-a^2}>\frac12a^2$ for $a\in(0,1]$ and
		$\nabla u$ does not vanish identically, so that \eqref{eq:LSI} yields
		\[
		K(u)>\frac12\norm{\nabla u}_2^2
		\ge \frac{\pi eN}{4}\exp\!\left(\frac{2L(u)}N\right).
		\]
		Since $u$ is an extremal and $N/2-2/N>0$, we conclude that
		\[
		\CN=\frac{e^{NL(u)/2}}{K(u)}
		<\frac4{\pi eN}\exp\!\left[\left(\frac N2-\frac2N\right)L(u)\right]
		\le\frac4{\pi eN}\bigl(H_Ne^{-h_N}\bigr)^{N-4/N},
		\]
		which is the upper bound in \eqref{eq:CN-bounds}.
	\end{proof}
	
	\par\bigskip
	\noindent{\bf Acknowledgments.}
	This work was completed during the first author's visit to the Institute of
	Mathematics of the Polish Academy of Sciences, and he thanks the institute
	for its excellent academic environment and warm hospitality.
	
	B. Li was supported by the China Scholarship Council (Grant No.
	202606170036) and by the Simons Foundation grant (award No. SFI--MPS--T--Institutes--00010825) and from State Treasury funds as part of a task commissioned by the Minister of Science and Higher Education under the project ``Organization of the Simons Semesters at the Banach Center--New Energies in 2026--2028''(agreement No. MNiSW/2025/DAP/491). J. Mederski was partly supported by the National Science
	Centre, Poland (Grant No. 2025/57/B/ST1/04804), and X. Zeng was partly
	supported by the National Science Centre, Poland (Grant No.
	2023/51/B/ST1/00968).

	\par\smallskip
	\noindent{\bf Data availability.} The manuscript has no associated data.
	
	\par\smallskip
	\noindent{\bf Conflict of interest.} The authors declare no conflict of interest.
	
	\raggedbottom
	
\end{document}